\documentclass[11pt]{article}

\usepackage[margin=1in]{geometry}
\usepackage{times}
\usepackage{graphicx}
\usepackage{amsmath,amssymb,amsthm,mathtools,bm,mathrsfs}
\usepackage{booktabs}
\usepackage{enumitem}
\usepackage{algorithm}
\usepackage[noend]{algpseudocode}
\usepackage{etoolbox}
\apptocmd{\thebibliography}{%
  \setlength{\itemsep}{2pt}%
  \setlength{\parskip}{0pt}%
  \setlength{\parsep}{0pt}%
}{}{}
\usepackage[colorlinks=true,linkcolor=blue!50!black,citecolor=blue!50!black,urlcolor=blue!50!black]{hyperref}
\usepackage[nameinlink,capitalize]{cleveref}
\usepackage{xcolor}
\usepackage{microtype}
\usepackage{float}
\numberwithin{equation}{section}

\newtheorem{theorem}{Theorem}[section]
\newtheorem{proposition}[theorem]{Proposition}
\newtheorem{lemma}[theorem]{Lemma}

\theoremstyle{definition}

\newtheorem{remark}[theorem]{Remark}
\newcommand{\R}{\mathbb{R}}
\newcommand{\E}{\mathbb{E}}
\newcommand{\Var}{\operatorname{Var}}
\newcommand{\WFR}{\operatorname{WFR}}
\newcommand{\KL}{\operatorname{KL}}
\newcommand{\supp}{\operatorname{supp}}
\newcommand{\Mplus}{\mathcal{M}_+}
\newcommand{\Mone}{\mathcal{M}_1}

\newcommand{\dd}{\mathrm{d}}
\newcommand{\Id}{\mathbf{I}}
\newcommand{\ac}{\mathrm{ac}}
\newcommand{\tr}{\mathrm{tr}}
\newcommand{\ann}{\mathrm{de}}
\newcommand{\cre}{\mathrm{bi}}
\newcommand{\reg}{\mathrm{reg}}

\title{\textbf{WFR-FM Revisited: Incorporating Pure Birth and Death Trajectories of Single Cells}}
\author{
Sui Wang$^1$\quad Peijie Zhou$^{2,3,*}$\quad Tiejun Li$^{1,2,3,*}$\\[0.4em]
\footnotesize $^1$ LMAM and School of Mathematical Sciences, Peking University, Beijing 100871, China.\\
\footnotesize $^2$ Center for Machine Learning Research, Peking University, Beijing 100871, China.\\
\footnotesize $^3$ National Engineering Laboratory for Big Data Analysis and Applications,\\[-0.1em]
\footnotesize Peking University, Beijing 100871, China.\\
\footnotesize $^*$ Corresponding authors: \texttt{pjzhou@pku.edu.cn; tieli@pku.edu.cn}.
}
\date{}

\begin{document}
\maketitle

\begin{abstract}
Wasserstein--Fisher--Rao flow matching (WFR-FM) combines dynamic unbalanced optimal transport with simulation-free regression. It is well suited to developmental processes, where cells change state while proliferation and apoptosis alter population mass. We refine the theoretical formulation of WFR-FM in two aspects. First, the semi-coupling used in the original formulation omits the singular residual components of the endpoint measures, which correspond to the pure cell birth and death processes. We construct a complete optimal semi-coupling by adding the missing one-sided components, thereby representing the full endpoint marginals. Second, building on this completion, we give a general construction of the conditional endpoint measures used in WFR flow matching. These revisions preserve the overall WFR flow-matching framework, and put the WFR-FM workflow on a solid mathematical footing.
\end{abstract}

\section{Introduction}

Reconstructing continuous cellular dynamics from temporal snapshots is a central challenge in contemporary computational biology \cite{waddingot,zhang2025review}. Since single-cell sequencing is inherently destructive, measurements yield population-level snapshots rather than tracked individual trajectories \cite{chen2022spatiotemporal,zheng2017massively}. Trajectory inference methods aim to recover the underlying biological processes from such snapshot data \cite{bunne2024optimal,waddingot,trajectorynet,zhang2025review}. In the context of embryogenesis, differentiation drives cells through gene expression space, while proliferation/birth and apoptosis/death modulate population sizes, leading to mass imbalance across observation times \cite{peng2024stvcr,TIGON,sun2025variational,DeepRUOT}. Consequently, the total cellular mass at different time points need not be conserved.

The Wasserstein--Fisher--Rao (WFR) metric extends dynamic optimal transport by allowing mass to move, grow, and vanish, making it well suited to such birth--death dynamics. WFR-FM uses this geometry to learn a velocity field and a growth rate function without simulating trajectories during training \cite{wfrfm}. Its construction combines an optimal entropy-transport (OET) plan with closed-form conditional WFR paths.

The semi-coupling used in the original construction \cite{wfrfm} is obtained by normalizing the OET plan. This normalization describes the endpoint mass covered by the OET marginals, but it can miss the mass that is singular with respect to those marginals. Consequently, the resulting coupling pair may fail to satisfy the full semi-coupling constraints. Moreover, sampling only from the source semi-coupling does not take into account a target-only birth component (the pure birth part).

We fill this gap in the present work. Starting from an OET optimizer, we use the endpoint Lebesgue decompositions to add the missing death and birth components and obtain a complete optimal semi-coupling. Conditional endpoint masses are then defined by Radon--Nikodym derivatives with respect to a common control measure. This includes traveling transport, pure birth, and pure death parts within the same flow-matching framework.
Our reformulation places the revised WFR-FM workflow on a solid mathematical footing.

\section{Mathematical background}
\label{sec:background}

\textbf{Notation setup.}
Let \(X=\R^d\), and \(\Mone(X), \Mplus(X)\) denote the space of probability measures and finite
nonnegative Radon measures on \(X\), respectively.  For \(\bm{z}=(\bm{x}_0,\bm{x}_1)\in Z:= X\times X\), let \(\pi_i(\bm{z})=\bm{x}_i\) denote the coordinate projection map for \(i=0,1\). Additionally, for any measurable map \(\phi: X \to X\), we define the pushforward measure operator \((\phi)_\#: \mathcal{M}_+(X) \to \mathcal{M}_+(X)\) by \( \bigl((\phi)_\# \mu\bigr)(A) := \mu\bigl(\phi^{-1}(A)\bigr),\) for any \(\mu \in \mathcal{M}_+(X)\) and any measurable set \(A \subseteq X\). For a locally compact space
\(E\), \(C_b(E)\) denotes the bounded continuous real-valued functions,
whereas \(C_0(E;V)\) denotes the continuous \(V\)-valued functions
vanishing at infinity, equipped with the supremum norm; we write
\(C_0(E):=C_0(E;\R)\). For an open Euclidean set \(E\),
\(C_c^1(E)\) denotes the continuously differentiable real-valued functions
with compact support.

We are given \(\mu_0,\mu_1\in\Mplus(X)\) with \(\mu_0(X)>0\) and \(\mu_1(X)>0\), representing observations at the endpoint times \(t=0\) and \(t=1\), without assuming equal total mass. The task is
to infer a WFR optimal transport (WFR-OT, defined in Eq.~\eqref{eq:dynamic-wfr}) interpolation between these endpoint observations
without simulating trajectories during training. We develop the
two-timepoint formulation here and present its multi-time extension in
\cref{sec:implementation}.

\textbf{Balanced flow matching.}
Flow matching learns a parameterized velocity field
\(\bm{v}_\theta(t,\bm{x})\) by regressing it against a prescribed velocity
\(\bm{u}_t\) which generates a probability distribution flow $\rho_t$ that matches the endpoint distributions $\rho_0=\mu_0$ at $t=0$  and $\rho_1=\mu_1$ at $t=1$, respectively
\cite{albergo2023stochasticinterpolants,cfm_lipman,liu2023rectifiedflow,cfm_tong}:
\[
\mathcal L_{\mathrm{FM}}(\theta)
=
\E_{\substack{t,\, \bm{x}\sim\rho_t}}
\left[
\left\|\bm{v}_\theta(t,\bm{x})-\bm{u}_t(\bm{x})\right\|_2^2
\right].
\]
Rather than computing from the marginal formulation, conditional flow
matching defines tractable conditional distributions
\(\rho_t(\cdot\mid\bm{z})\) and their associated conditional velocity fields
\(\bm{u}_t(\cdot\mid\bm{z})\), indexed by \(\bm{z}\sim q\). The
corresponding regression loss is given by
\[
\mathcal L_{\mathrm{CFM}}(\theta)
=
\E_{\substack{t,\,\bm{z}\sim q,\,
\bm{x}\sim\rho_t(\cdot\mid\bm{z})}}
\left[
\left\|\bm{v}_\theta(t,\bm{x})
-\bm{u}_t(\bm{x}\mid\bm{z})\right\|_2^2
\right].
\]
Under the usual regularity and integrability assumptions, the conditional
and marginal objectives have the same optimizer $\bm{v}_{\theta}(t,\bm{x})$. In practice,  one typically chooses $\bm{z}=(\bm{x}_0,\bm{x}_1)\in Z$.

It can be shown that when $\bm{u}_t(\bm{x}\mid\bm{z})=\bm{x}_1-\bm{x}_0$ and $\rho_t(\bm{x}\mid\bm{z})=\delta(\bm{x}-\bm{x}_t)$, with $\bm{x}_t=(1-t)\bm{x}_0+t\bm{x}_1$ and $\bm{z}\sim q=\gamma$, where $\gamma$ is the  optimal 2-Wasserstein OT coupling  for the problem
\begin{equation}
W_2(\mu_0,\mu_1) =\left(\inf_{\gamma\in \Mone(Z),(\pi_0)_\#\gamma=\mu_0,\ 
(\pi_1)_\#\gamma=\mu_1}\int_{Z} \|\bm{x}_1-\bm{x}_0\|^2  \gamma(\dd\bm{z})\right)^\frac12,
\end{equation}
we recover the Benamou-Brenier dynamic OT formulation \cite{Benamou2000}:
\begin{equation}
\begin{gathered}
\mathrm{BB}(\mu_0,\mu_1)=\inf_{\rho,\bm{u}}
\int_0^1\int_X
\frac12\|\bm{u}_t(\bm{x})\|_2^2
\rho_t(\dd\bm{x})\dd t, \ \ 
\textnormal{s.t.}\ 
\partial_t\rho_t
+\nabla_{\bm{x}}\cdot(\rho_t\bm{u}_t)=0,
 \ \rho_0=\mu_0,\ \rho_1=\mu_1
\end{gathered}
\label{eq:dynamic-ot}
\end{equation}
with the relation $\mathrm{BB}(\mu_0,\mu_1)=\frac12W_2^2(\mu_0,\mu_1)$.
For a general coupling $q$, the transport equation and boundary conditions still hold, but without the selection mechanism provided by minimization of the kinetic energy loss. In the above examples, $\mu_0,\mu_1\in \Mone(X)$.

\textbf{WFR optimal transport.}
The WFR metric
\cite{chizat2018interpolating,chizat2018unbalanced,liero2018optimal} in unbalanced OT is
defined by
\begin{equation}
\begin{aligned}
&\WFR_\delta^2(\mu_0,\mu_1)
=
\inf_{\rho,\bm{u},g}
\frac12\int_0^1\int_X
\left(\|\bm{u}_t(\bm{x})\|_2^2
+\delta^2|g_t(\bm{x})|^2\right)
\rho_t(\dd\bm{x})\dd t,
\\
&\textnormal{s.t.}\qquad\quad
\partial_t\rho_t
+\nabla_{\bm{x}}\cdot(\rho_t\bm{u}_t)=\rho_tg_t,
 \quad \rho_0=\mu_0,\quad \rho_1=\mu_1,
\end{aligned}
\label{eq:dynamic-wfr}
\end{equation}
where \(g:[0,1]\times\R^d\to\R\) denotes the growth rate of the considered system. To solve the high-dimensional transport-with-growth partial differential equation (PDE) in \eqref{eq:dynamic-wfr}, we adopt a particle-based formulation to represent its solution. Suppose that \(\bm{u}\) and \(g\) are regular
enough for the characteristic equations to generate a unique flow
\(\bm{\phi}:[0,1]\times\R^d\to\R^d\). Given
\(m_0(\bm{x})>0\), the position and mass associated with the initial
point \(\bm{x}\) evolve according to
\[
\frac{\dd}{\dd t}
\begin{pmatrix}
\bm{\phi}_t(\bm{x})\\[0.1em]
\log m_t(\bm{x})
\end{pmatrix}
=
\begin{pmatrix}
\bm{u}_t(\bm{\phi}_t(\bm{x}))\\[0.1em]
g_t(\bm{\phi}_t(\bm{x}))
\end{pmatrix},
\qquad
\bm{\phi}_0(\bm{x})=\bm{x},\quad m_0(\bm{x})\ \text{given}.
\]
For each \(t\), these characteristics define a mass-varying push-forward
\((\bm{\phi}_t)_\#:\Mplus(\R^d)\to\Mplus(\R^d)\) by 
\[
\rho_t:=(\bm{\phi}_t)_\#(a_t \rho_0)\qquad  \mathrm{with}\ \  a_t:= \frac{m_t}{m_0}.
\]
If
\(\rho_0\) is a density and \(\bm{\phi}_t\) is a diffeomorphism, the
resulting density is
\[
\rho_t(\bm{x})
=
\Big((\bm{\phi}_t)_\#(a_t\rho_0)\Big)(\bm{x})
:=
\rho_0\!\left(\bm{\phi}_t^{-1}(\bm{x})\right)
\left|\det\nabla_{\bm{x}}\bm{\phi}_t^{-1}\right|
\frac{m_t\!\left(\bm{\phi}_t^{-1}(\bm{x})\right)}
{m_0\!\left(\bm{\phi}_t^{-1}(\bm{x})\right)}.
\]
Equivalently, \(\rho_t\) satisfies the continuity equation with a growth term
\[
\partial_t\rho_t(\bm{x})
+\nabla_{\bm{x}}\cdot
\left(\rho_t(\bm{x})\bm{u}_t(\bm{x})\right)
=g_t(\bm{x})\rho_t(\bm{x}).
\]
The pointwise push-forward formula requires the stated regularity and
positive initial mass. For general measure-valued paths $\rho_t$, possibly with zero-mass endpoints or singular components, the continuity equation is instead understood in the weak sense
\cite{chizat2018interpolating,chizat2018unbalanced,liero2018optimal}.

\textbf{Weighted-Dirac geodesics.}
To construct conditional paths for WFR flow matching, we first consider
two weighted Dirac measures \(m_0\delta_{\bm{x}_0}\) and
\(m_1\delta_{\bm{x}_1}\). Their squared WFR distance is
\begin{equation}
c_\delta(\bm{x}_0,m_0;\bm{x}_1,m_1)
=
2\delta^2\left[
m_0+m_1
-2\sqrt{m_0m_1}\,
\overline{\cos}\left(
\frac{d}{2\delta}
\right)
\right],
\label{eq:dirac-cost}
\end{equation}
with \(\overline{\cos}(r):=\cos(\min\{r,\pi/2\})\) and
\(d:=\|\bm{x}_1-\bm{x}_0\|_2\). Theorem~4.1 and Proposition~4.2 of
\cite{chizat2018interpolating} give the following cases. If
\(d<\pi\delta\), the unique geodesic is the \textbf{traveling Dirac} for $m_0,m_1>0$. With
\(\bm{e}=(\bm{x}_1-\bm{x}_0)/d\) for \(d>0\), it satisfies
\begin{equation}
m_t=At^2-2Bt+m_0,
\qquad
\dot{\bm{x}}_tm_t=\bm{\omega}_0,
\label{eq:travelling-dirac}
\end{equation}
where
\begin{equation}
\left\{
\begin{aligned}
A&=m_0+m_1-2\sqrt{\frac{m_0m_1}{1+\tau^2}},
&\qquad
B&=m_0-\sqrt{\frac{m_0m_1}{1+\tau^2}},
\\
\bm{\omega}_0&=
2\delta\tau\sqrt{\frac{m_0m_1}{1+\tau^2}}\,\bm{e},
&\qquad
\tau&=\tan\left(\frac{d}{2\delta}\right).
\end{aligned}
\right.
\label{eq:AB}
\end{equation}
For \(d=0\), the formula is understood with
\(\bm{\omega}_0=\bm{0}\).

If \(d>\pi\delta\), the unique geodesic is the \textbf{Hellinger geodesic},
which has no transport and is given, for each \(t\in[0,1]\), by
\(\rho_t=(1-t)^2m_0\delta_{\bm{x}_0}
+t^2m_1\delta_{\bm{x}_1}\). At
\(d=\pi\delta\), this path is still a geodesic, but it is not unique. For $m_1=0$ (pure death) or $m_0=0$ (pure birth), the one-sided paths are given by
\begin{equation}
\rho_t^{\ann}=m_0(1-t)^2\delta_{\bm{x}_0},
\qquad
\rho_t^{\cre}=m_1t^2\delta_{\bm{x}_1},
\qquad 0<t<1.
\label{eq:one-sided-dirac}
\end{equation}

\textbf{Static WFR formulation.}
To construct the conditional WFR flow matching, we utilize
the equivalent static semi-coupling formulation of the dynamic WFR problem
\cite{chizat2018unbalanced,liero2018optimal}. Set \(Z=X\times X\) and let
\(\pi_i\) denote the \(i\)-th projection:
\begin{subequations}
\label{eq:static-dynamic}
\begin{equation}
\WFR_\delta^2(\mu_0,\mu_1)
=
\min_{(\Gamma_0,\Gamma_1)\in\Gamma(\mu_0,\mu_1)}
J_\delta(\Gamma_0,\Gamma_1).
\label{eq:static-dynamic-objective}
\end{equation}
\begin{equation}
\left\{
\begin{aligned}
J_\delta(\Gamma_0,\Gamma_1)
&:=
\int_Z
c_\delta\left(
\pi_0(\bm{z}),\frac{\dd\Gamma_0}{\dd\lambda}(\bm{z});
\pi_1(\bm{z}),\frac{\dd\Gamma_1}{\dd\lambda}(\bm{z})
\right)\lambda(\dd\bm{z}),
\\
\Gamma(\mu_0,\mu_1)
\!&:=
\left\{
(\Gamma_0,\Gamma_1)\in\Mplus(Z)^2:
(\pi_0)_\#\Gamma_0=\mu_0,\ 
(\pi_1)_\#\Gamma_1=\mu_1
\right\}.
\end{aligned}
\right.
\label{eq:semi-coupling-set}
\end{equation}
\end{subequations}
Here \((\Gamma_0,\Gamma_1)\in  \Gamma(\mu_0,\mu_1)\) is called a semi-coupling of $\mu_0$ and $\mu_1$, and \(\lambda\) is any finite common control measure satisfying \(\Gamma_0,\Gamma_1\ll\lambda\).
The formulation in \eqref{eq:static-dynamic} is independent of the choice of
\(\lambda\) because
\(c_\delta(\bm{x}_0,m_0;\bm{x}_1,m_1)\) is positively
one-homogeneous in the two mass variables.

\textbf{Optimal entropy transport.}
To solve the static WFR problem, we utilize its equivalent optimal
entropy-transport (OET) formulation
\cite{chizat2018unbalanced,liero2018optimal}. For
\(\gamma\in\Mplus(Z)\), let
\(\eta_i=(\pi_i)_\#\gamma\), \(i=0,1\), denote its marginals,
\begin{equation}
\begin{aligned}
\WFR_\delta^2(\mu_0,\mu_1)
=2\delta^2\inf_{\gamma\in\Mplus(Z)}
\bigg\{
&\int_Z
-2\log\overline{\cos}\bigg(
\frac{\|\bm{x}_1-\bm{x}_0\|_2}{2\delta}
\bigg)\gamma(\dd\bm{x}_0,\dd\bm{x}_1)
\\[-0.2em]
&+\KL(\eta_0\mid\mu_0)
+\KL(\eta_1\mid\mu_1)
\bigg\}.
\end{aligned}
\label{eq:oet-main}
\end{equation}
Here, for finite nonnegative measures,
\(\KL(\eta\mid\mu):=\int_X(r\log r-r+1)\,\dd\mu\) if \(\eta\ll\mu\) with
\(\eta=r\mu\), and \(\KL(\eta\mid\mu):=+\infty\) otherwise.
The complete semi-coupling associated with an OET optimizer is the following
corrected version of the construction used in WFR-FM \cite{wfrfm}.

\begin{theorem}
\label{thm:complete-semicoupling-main}
Let \(\gamma^\star\) solve \eqref{eq:oet-main}, set
\(\eta_i=(\pi_i)_\#\gamma^\star\), and let
\(\mu_i=w_i\eta_i+\mu_i^\perp\) be the  Lebesgue decomposition of
\(\mu_i\) with respect to \(\eta_i\), where
\(w_i\coloneqq\dd\mu_i^{\ac}/\dd\eta_i\) and
\(\mu_i^\perp\perp\eta_i\), \(i=0,1\).
For any probability measures \(\nu_0,\nu_1\in\Mone(X)\), define
\begin{equation}
\Gamma_0^\star=(w_0\circ\pi_0)\gamma^\star+\mu_0^\perp\otimes\nu_1,
\qquad
\Gamma_1^\star=(w_1\circ\pi_1)\gamma^\star+\nu_0\otimes\mu_1^\perp,
\label{eq:complete-semicoupling-main}
\end{equation}
where \(\alpha\otimes\beta\) denotes the product measure on
\(Z=X\times X\). Then
\((\Gamma_0^\star,\Gamma_1^\star)\) belongs to
\(\Gamma(\mu_0,\mu_1)\) and solves
\eqref{eq:static-dynamic}.
\end{theorem}
The proof of Theorem \ref{thm:complete-semicoupling-main} is given in
Appendix~\ref{sec:corrected-semicoupling}.

The singular residuals appearing in
Theorem~\ref{thm:complete-semicoupling-main} are determined by the WFR
distance cutoff. They consist of endpoint mass lying at distance
at least \(\pi\delta\) from the support of the opposite endpoint measure.
This characterization follows from
\cite[Theorem~6.3 and the discussion following
Theorem~7.20]{liero2018optimal} and is stated formally below.

\begin{proposition}\label{prop:singular-residuals}
Let \(\gamma^\star\), \(\eta_i\), and \(\mu_i^\perp\) be as in
Theorem~\ref{thm:complete-semicoupling-main}. Then
\(\mu_0^\perp=\mu_0|_{M_{0,1}^{\delta}}\) and
\(\mu_1^\perp=\mu_1|_{M_{1,0}^{\delta}}\), where
\(M_{0,1}^{\delta}:=\{\bm{x}_0\in X:
\operatorname{dist}(\bm{x}_0,\supp\mu_1)\geq\pi\delta\}\) and
\(M_{1,0}^{\delta}:=\{\bm{x}_1\in X:
\operatorname{dist}(\bm{x}_1,\supp\mu_0)\geq\pi\delta\}\).
The restriction of a measure \(\mu\) to a Borel set \(A\) is
defined by
\((\mu|_A)(B):=\mu(A\cap B)\) for every Borel set \(B\).
\end{proposition}
The proof of Proposition \ref{prop:singular-residuals} is given in Appendix~\ref{sec:singular-residual-proof}.

\begin{remark}\label{rem:wfr-scale}
When WFR is used to model single-cell data, \(\delta\) controls the relative
cost of cell-state transport and mass change. A larger \(\delta\) makes mass gain or loss
more costly relative to transport, favoring connections between successive
observed distributions through continuous changes in cell state. A smaller
\(\delta\) lowers the relative cost of mass change, allowing changes in the
observed distributions to be explained more readily by mass gain or loss.

For example, in embryonic development, if strong developmental continuity is expected
between successive observations, a relatively large \(\delta\) can be chosen
so that biologically plausible cell-state displacements fall below the
distance cutoff \(\pi\delta\). This choice expresses a modeling assumption about
developmental continuity. Its specific value depends on the distance scale
in the cell-state space and the state changes expected over the observation
interval. Thus, \(\delta\) remains a modeling hyperparameter whose choice
depends on the application.
\end{remark}

\section{Revisiting WFR flow matching}

In this section, we first review the conditional unbalanced flow-matching (CUFM) formulation of WFR-FM and then present the corrected choice of the conditioning measure \(q\) induced by the complete semi-coupling. We cite the theorems in Section \ref{sec:UFM} without proof. Proofs of the new statements in Section \ref{sec:solving-dynamic-wfr} are given in Appendices~\ref{sec:dummy-coordinate-proof}--\ref{sec:wfr-recovery-proof}.

\subsection{Unbalanced flow matching}\label{sec:UFM}

Let \(\rho_t\) be a measure-valued path generated by a velocity field \(\bm{u}_t\)
and a growth rate \(g_t\). WFR flow matching learns
\(\bm{v}_\theta(t,\bm{x})\) and \(g_\phi(t,\bm{x})\) through the unbalanced
flow-matching objective
\begin{equation}
\mathcal L_{\mathrm{UFM}}(\theta,\phi)
=
\int_0^1\int_X
\left[
\|\bm{v}_\theta(t,\bm{x})-\bm{u}_t(\bm{x})\|_2^2
+\kappa_{\mathrm{FM}}|g_\phi(t,\bm{x})-g_t(\bm{x})|^2
\right]
\rho_t(\dd\bm{x})\dd t,
\label{eq:UFM}
\end{equation}
where \(\kappa_{\mathrm{FM}}>0\) balances the velocity and growth terms.
Following \cite{wfrfm}, assume \(\bm{z}\sim \tilde{q}:=q/q(Z)\), where conditional measure $q$ is to be specified in Sec. \ref{sec:CondMeasure} and $q(Z)$ is the normalization constant.   Define the conditional
measure path
\(
\rho_t(\bm{x}\mid\bm{z})
=m_t(\bm{z})\tilde{\rho}_t(\bm{x}\mid\bm{z})
\), where \(m_t(\bm{z})\) is its mass and
\(\tilde{\rho}_t(\cdot\mid\bm{z})\) is a probability measure. Its
conditional velocity field and growth rate satisfy
\begin{equation}
\partial_t\rho_t(\bm{x}\mid\bm{z})
+\nabla_{\bm{x}}\cdot\bigl(
\rho_t(\bm{x}\mid\bm{z})\bm{u}_t(\bm{x}\mid\bm{z})
\bigr)
=\rho_t(\bm{x}\mid\bm{z})g_t(\bm{x}\mid\bm{z}).
\label{eq:conditional-ce-general}
\end{equation}
Define the marginal measure path
\begin{equation}
\rho_t(\bm{x})
=\int_Z\rho_t(\bm{x}\mid\bm{z})q(\dd\bm{z}),
\label{eq:generic-marginal-path}
\end{equation}
where the normalization constant $q(Z)$ is absorbed into the measure $q$, and the corresponding marginal velocity field and growth rate
\begin{equation}
\bm{u}_t(\bm{x})
=
\int_Z\bm{u}_t(\bm{x}\mid\bm{z})
\frac{\rho_t(\bm{x}\mid\bm{z})}{\rho_t(\bm{x})}
q(\dd\bm{z}),
\qquad
g_t(\bm{x})
=
\int_Z g_t(\bm{x}\mid\bm{z})
\frac{\rho_t(\bm{x}\mid\bm{z})}{\rho_t(\bm{x})}
q(\dd\bm{z}).
\label{eq:generic-marginal-fields}
\end{equation}
We remark that, for clarity, we use the densities of the measure $\rho_t(\bm{x})$ and $\rho_t(\bm{x}\mid\bm{z})$ to express the conditional distribution of $\bm{z}|\bm{x}$; its rigorous formulation via the  kernel $\Pi_t(\dd\bm{z}\mid\bm{x})$ is given  in Appendix~\ref{sec:exact-dirac-geodesic-proof}.

With the above construction, we have the following result in
\cite[Theorem~4.1]{wfrfm}.
\begin{theorem}
\label{thm:generic-marginalization}
The marginal velocity field and rate function in
\eqref{eq:generic-marginal-fields} generate the marginal measure path
\eqref{eq:generic-marginal-path}, for any \(q\) independent
of \(\bm{x}\) and \(t\), in the sense that $(\rho_t, \bm{u}_t,g_t)$ satisfy the transport-with-growth PDE in \eqref{eq:dynamic-wfr}.
\end{theorem}
Note that the boundary conditions of $\rho_t$ are specified only after $\rho_t(\bm{x}\mid\bm{z})$ and $q$ have been specified.

\textbf{Tractable conditional measure paths.} Let
\(m_t(\bm{z})\), \(\bm{\eta}_t(\bm{z})\), and
\(\sigma_t(\bm{z})>0\) be continuously differentiable in \(t\). We can choose the
conditional Gaussian measure path (CGMP)
\begin{equation}
\tilde{\rho}_t(\bm{x}\mid\bm{z})
=
\mathcal N\!\left(
\bm{x}\mid\bm{\eta}_t(\bm{z}),\sigma_t(\bm{z})^2\Id
\right),
\qquad
\rho_t(\bm{x}\mid\bm{z})
=
m_t(\bm{z})\tilde{\rho}_t(\bm{x}\mid\bm{z}),
\label{eq:CGMP-general}
\end{equation}
and obtain the conditional vector field and growth rate function as follows \cite[Proposition~4.1]{wfrfm}.
\begin{proposition}
\label{prop:conditional-gaussian-fields}
For the conditional Gaussian measure path in \eqref{eq:CGMP-general}, the
conditional vector field and growth rate function have the form
\begin{equation}
\bm{u}_t(\bm{x}\mid\bm{z})
=
\frac{\sigma_t'(\bm{z})}{\sigma_t(\bm{z})}
\bigl(\bm{x}-\bm{\eta}_t(\bm{z})\bigr)
+
\bm{\eta}_t'(\bm{z}),
\qquad
g_t(\bm{x}\mid\bm{z})
=
\partial_t\ln m_t(\bm{z}).
\label{eq:conditional-fields-general}
\end{equation}
\end{proposition}

\textbf{Conditional loss design.} With the conditional fields above, the
CUFM objective is
\begin{equation}
\mathcal L_{\mathrm{CUFM}}(\bm{\theta},\bm{\phi})
=
q(Z)\E_{\substack{
t\sim\mathcal U[0,1],\,\bm{z}\sim \tilde{q},\,
\bm{x}\sim\tilde{\rho}_t(\cdot\mid\bm{z})
}}
\!
\left(
\|\bm{v}_{\bm{\theta}}-\bm{u}_t(\bm{x}\mid\bm{z})\|_2^2
+\kappa_{\mathrm{FM}}
|g_{\bm{\phi}}-g_t(\bm{x}\mid\bm{z})|^2
\right)m_t(\bm{z})
.
\label{eq:generic-CUFM}
\end{equation}
The following gradient equivalence is recalled from
\cite[Theorem~4.2]{wfrfm}.
\begin{theorem}
\label{thm:generic-gradient-equivalence}
If \(\rho_t(\bm{x})>0\) for all \(\bm{x}\in\mathcal X\) and
\(t\in[0,1]\), and \(q\) is independent of \(\bm{x}\) and \(t\), then
the UFM and CUFM objectives have identical gradients with respect to
\((\bm{\theta},\bm{\phi})\), i.e.,
\[
\nabla_{\bm{\theta},\bm{\phi}}
\mathcal L_{\mathrm{UFM}}(\bm{\theta},\bm{\phi})
=
\nabla_{\bm{\theta},\bm{\phi}}
\mathcal L_{\mathrm{CUFM}}(\bm{\theta},\bm{\phi}).
\]
\end{theorem}

\subsection{Solving the dynamic WFR problem}
\label{sec:solving-dynamic-wfr}

Let \((\Gamma_0^\star,\Gamma_1^\star)\) be a complete optimal
semi-coupling in Theorem~\ref{thm:complete-semicoupling-main}. Following
the static semi-coupling formulation, we take any measure
\(\lambda\in\Mplus(Z)\) such that
\begin{equation}
\Gamma_0^\star\ll\lambda,
\qquad
\Gamma_1^\star\ll\lambda,
\label{eq:lambda-generic}
\end{equation}
and define
\begin{equation}
m_0(\bm{z})=\frac{\dd\Gamma_0^\star}{\dd\lambda}(\bm{z}),
\qquad
m_1(\bm{z})=\frac{\dd\Gamma_1^\star}{\dd\lambda}(\bm{z}).
\label{eq:conditional-endpoint-masses}
\end{equation}
Here \(\bm{z}=(\bm{x}_0,\bm{x}_1)\in Z\), and we set
\(q\coloneqq\lambda\). For the flow-matching construction considered below, if \(\gamma^\star \neq 0\), take any \((\bar{\bm{x}}_0,\bar{\bm{x}}_1)\) in the support of \(\gamma^\star\) satisfying \(\|\bar{\bm{x}}_1-\bar{\bm{x}}_0\|_2 < \pi\delta\), and let \(\nu_i = \delta_{\bar{\bm{x}}_i}\) for \(i=0,1\). In the degenerate case \(\gamma^\star = 0\), choose instead \(\bar{\bm{x}}_0 \in \operatorname{supp}\mu_1\) and \(\bar{\bm{x}}_1 \in \operatorname{supp}\mu_0\), and define \(\nu_0,\nu_1\) in the same way. We then define 
\begin{equation}\label{eq:3branch}
\Gamma_i^{\tr}:=(w_i\circ\pi_i)\gamma^\star\ \ (i=0,1);\quad 
\Gamma_0^{\ann}:=\mu_0^\perp\otimes\nu_1,\ \Gamma_1^{\ann}\coloneqq 0;\quad \mbox{and}\quad
\Gamma_0^{\cre}\coloneqq0,\ \Gamma_1^{\cre}:=\nu_0\otimes\mu_1^\perp,
\end{equation}
 where the superscripts `$\tr$', `$\ann$', and `$\cre$' mean \textit{transport, death}, and \textit{birth}, respectively. The measures  \(\Gamma_0^{\tr}\) and \(\Gamma_1^{\tr}\) form the transport branch, \(\Gamma_0^{\ann}\) and \(\Gamma_1^{\ann}\) form the death branch, and \(\Gamma_0^{\cre}\) and \(\Gamma_1^{\cre}\) form the birth branch of the conditional measure $q$ to be mentioned in Section \ref{sec:CondMeasure}.

\begin{lemma}
\label{lem:dummy-coordinate-invariance}
The measures \(\Gamma_0^{\tr}\), \(\Gamma_0^{\ann}\), and \(\Gamma_1^{\cre}\) are
pairwise mutually singular. Moreover, the CUFM objective and its minimizers
are independent of the admissible choices of the dummy points
\(\bar{\bm{x}}_0\) and \(\bar{\bm{x}}_1\) when $q:=\lambda$ is chosen according to either  \eqref{eq:symmetric-conditional-measure} or \eqref{eq:three-branch-conditional-measure}.
\end{lemma}
The proof of Lemma \ref{lem:dummy-coordinate-invariance} is given in Appendix~\ref{sec:dummy-coordinate-proof}.

Since the dynamic WFR geodesics between weighted Dirac measures are
explicitly given in Section~\ref{sec:background}, for each
\(\bm{z}=(\bm{x}_0,\bm{x}_1)\) we choose the corresponding special CGMP
with fixed \(\sigma>0\):
\begin{equation}
\tilde{\rho}_t(\bm{x}\mid\bm{z})
=\mathcal N\!\left(
\bm{x}\mid\bm{\eta}_t(\bm{z}),\sigma^2\Id
\right),
\qquad
\rho_t(\bm{x}\mid\bm{z})
=m_t(\bm{z})\tilde{\rho}_t(\bm{x}\mid\bm{z}),
\label{eq:revised-wfr-conditional-path}
\end{equation}
For the traveling Dirac path, its center is
\(\bm{\eta}_t(\bm{z})=\bm{x}_0+\bm{\omega}_0(\bm{z})
\allowbreak\int_0^t 1/m_s(\bm{z})\dd s\), where \(m_t(\bm{z})\) and
\(\bm{\omega}_0(\bm{z})\) are given by
\eqref{eq:travelling-dirac}--\eqref{eq:AB}; for the pure-death path, take \(\bm{\eta}_t(\bm{z})=\bm{x}_0\)
 and
\(m_t(\bm{z})=m_0(\bm{z})(1-t)^2\); for the pure-birth path, take \(\bm{\eta}_t(\bm{z})=\bm{x}_1\)
and 
\(m_t(\bm{z})=m_1(\bm{z})t^2\). Their conditional vector field and
growth rate are
\begin{equation}
\bm{u}_t(\bm{x}\mid\bm{z})
=\bm{\eta}_t'(\bm{z}),
\qquad
g_t(\bm{x}\mid\bm{z})
=\begin{cases}
m_t'(\bm z)/m_t(\bm z),&m_t(\bm z)>0,\\
0,&m_t(\bm z)=0,
\end{cases}
\qquad 0<t<1.
\label{eq:revised-wfr-conditional-fields}
\end{equation}
Let \((\rho_t^\sigma,\bm{u}_t^\sigma,g_t^\sigma)\) be the marginal
triplet induced by the conditional Gaussian measure paths in
\eqref{eq:revised-wfr-conditional-path}, and \((\rho_t^0,\bm{u}_t^0,g_t^0)\) be the marginal
triplet induced by the conditional weighted-Dirac paths. We have the following characterization on \((\rho_t^0,\bm{u}_t^0,g_t^0)\) and the relation between \((\rho_t^\sigma,\bm{u}_t^\sigma,g_t^\sigma)\)  and \((\rho_t^0,\bm{u}_t^0,g_t^0)\).
\begin{lemma}
\label{lem:exact-dirac-geodesic} The measure-valued path \(\rho_t^0\) is a
constant-speed WFR geodesic from \(\mu_0\) to \(\mu_1\), and its marginal
fields \((\bm{u}^0,g^0)\) solve the dynamic WFR problem in
\eqref{eq:dynamic-wfr}. Moreover, the CUFM and UFM population objectives
coincide, and their minimizers are \((\bm{u}^0,g^0)\), up to
\(\rho_t^0(\dd\bm{x})\otimes\dd t\)-null sets.
\end{lemma}

\begin{theorem}
\label{thm:complete-wfr-recovery}
\(\rho_t^\sigma\rightharpoonup\rho_t^0\) for every
\(t\in[0,1]\) as \(\sigma\to0\). Let
\(\varphi_\sigma=\mathcal N(\bm{0},\sigma^2\Id)\) and define the
finite Gaussian coupling
\[
\mathsf P_t^\sigma(\dd\bm{y},\dd\bm{x})
:=
\rho_t^0(\dd\bm{y})
\varphi_\sigma(\bm{x}-\bm{y})\dd\bm{x}.
\]
Then the marginal fields converge in the following mean-square
sense:
\[
\begin{aligned}
&\lim_{\sigma\to0}\int_0^1\int_{X\times X}
\|\bm{u}_t^\sigma(\bm{x})-\bm{u}_t^0(\bm{y})\|_2^2
\,\mathsf P_t^\sigma(\dd\bm{y},\dd\bm{x})\dd t=0,\\[-0.1em]
&\lim_{\sigma\to0}\int_0^1\int_{X\times X}
|g_t^\sigma(\bm{x})-g_t^0(\bm{y})|^2
\,\mathsf P_t^\sigma(\dd\bm{y},\dd\bm{x})\dd t=0.
\end{aligned}
\]
\end{theorem}

The proofs of Lemma \ref{lem:exact-dirac-geodesic} and Theorem \ref{thm:complete-wfr-recovery} are given in Appendices~\ref{sec:exact-dirac-geodesic-proof} and \ref{sec:wfr-recovery-proof}, respectively.

\section{WFR-FM implementation}
\label{sec:implementation}

\subsection{Special conditional measures}\label{sec:CondMeasure}

The conditional measure \(q\) in
Section~\ref{sec:solving-dynamic-wfr} admits two useful specializations.

\textbf{Symmetric conditional measure.}
A natural construction treats the two endpoint semi-couplings symmetrically:
\begin{equation}
q\coloneqq\Gamma_0^\star+\Gamma_1^\star,
\qquad
q(Z)=\mu_0(X)+\mu_1(X).
\label{eq:symmetric-conditional-measure}
\end{equation}
The conditional endpoint masses are
\(m_i=\dd\Gamma_i^\star/\dd q\), \(i=0,1\), and satisfy
\(m_0+m_1=1\) \(q\)-almost everywhere.

\textbf{Three-branch conditional measure.}
To revise the source semi-coupling adopted as the conditional measure in
\cite{wfrfm}, define
\begin{equation}
q
\coloneqq\Gamma_0^{\tr}+\Gamma_0^{\ann}+\Gamma_1^{\cre}
=\Gamma_0^\star+\Gamma_1^{\cre},
\qquad
q(Z)=\mu_0(X)+\mu_1^\perp(X).
\label{eq:three-branch-conditional-measure}
\end{equation}
The measures  \(\Gamma_i^{\tr}\), \(\Gamma_i^{\ann}\), and \(\Gamma_i^{\cre}\)  are the corresponding transport, death, and birth branches, respectively, defined in \eqref{eq:3branch}.

\begin{proposition}
\label{prop:transport-branch-control}
The measures in the transport branch satisfy
\(\Gamma_0^{\tr}\sim\Gamma_1^{\tr}\sim\gamma^\star\). Moreover, the
three-branch conditional measure \(q\) defined in
\eqref{eq:three-branch-conditional-measure} satisfies
\(\Gamma_0^\star\ll q\) and \(\Gamma_1^\star\ll q\).
\end{proposition}
The proof of Proposition \ref{prop:transport-branch-control} is given in Appendix~\ref{sec:source-complete-proof}.

With this branchwise construction, the following identities hold
\(q\)-almost everywhere on their respective branches:
\((m_0,m_1)=(1,(\dd\Gamma_1^{\tr}/\dd\Gamma_0^{\tr})(\bm{z}))\) on the
transport branch, \((m_0,m_1)=(1,0)\) on the death branch, and
\((m_0,m_1)=(0,1)\) on the birth branch.

\subsection{Multi-timepoint formulation and training workflow}
\label{subsec:training-workflow}

Given samples from \(\mu_{t_0},\mu_{t_1},\ldots,\mu_{t_K}\) at
\(t_0<t_1<\cdots<t_K\), the goal is to reconstruct a continuous measure path
that agrees with all observed time points. We write
\begin{equation}
\begin{aligned}
&\WFR_\delta^2(\{\mu_{t_0},\ldots,\mu_{t_K}\})
:=
\inf_{\rho,\bm{u},g}
\frac{t_K-t_0}{2}
\int_{t_0}^{t_K}\int_X
\left(\|\bm{u}_t(\bm{x})\|_2^2+\delta^2|g_t(\bm{x})|^2\right)
\rho_t(\dd\bm{x})\dd t,
\\[-0.2em]
&\textnormal{s.t.}\qquad\quad
\partial_t\rho_t+\nabla_{\bm{x}}\cdot(\rho_t\bm{u}_t)=\rho_tg_t,
\quad
\rho_{t_k}=\mu_{t_k},\quad k=0,\ldots,K.
\end{aligned}
\label{eq:multi-time-wfr}
\end{equation}
The problem is solved over each interval between successive timepoints by decomposition into subintervals, while the velocity field and growth rate networks are shared across all time intervals
\cite{wfrfm}.

\textbf{Discrete implementation.} For the revised workflow, we use the
three-branch conditional measure in
\eqref{eq:three-branch-conditional-measure} on every time interval.
Before solving OET, we identify the pure-birth and pure-death
components from the full endpoint supports using the distance cutoff
\(\pi\delta\), as in Proposition~\ref{prop:singular-residuals}.
During the OET solve, all plan entries with
\(\|\bm{x}-\bm{y}\|_2\geq\pi\delta\) are explicitly set to zero.

For an empirical OET plan \(\gamma^\star\) between two successive observations,
the two measures on its transport branch can be computed directly as
\begin{equation}
\Gamma_0^{\tr}(\bm{x},\bm{y})
=
\frac{\gamma^\star(\bm{x},\bm{y})}
{\sum_{\bm{y}'}\gamma^\star(\bm{x},\bm{y}')}
\bigl(\mu_0-\mu_0^\perp\bigr)(\bm{x}),
\qquad
\Gamma_1^{\tr}(\bm{x},\bm{y})
=
\frac{\gamma^\star(\bm{x},\bm{y})}
{\sum_{\bm{x}'}\gamma^\star(\bm{x}',\bm{y})}
\bigl(\mu_1-\mu_1^\perp\bigr)(\bm{y}).
\label{eq:discrete-transport-components}
\end{equation}
We remark that the effective entries $(\bm{x},\bm{y})$ of \(\Gamma_0^{\tr}\) and \(\Gamma_1^{\tr}\) are only those for $(\bm{x}_i,\bm{y}_j)$ with $\mu_0=\sum_i a_i\delta_{\bm{x}_i}$ and $\mu_1=\sum_j b_j\delta_{\bm{y}_j}$. The quotient is set to zero when its denominator vanishes. The death
source points are drawn from \(\mu_0^\perp\), while the birth target
points are drawn from \(\mu_1^\perp\).

Solver details are given in Appendix~\ref{sec:experimental-settings}.
Algorithm~\ref{alg:wfrfm-revised} summarizes the complete procedure.
\begin{algorithm}[!t]
\begingroup
\footnotesize
\begin{minipage}{1\textwidth}
\setlength{\parskip}{0pt}
\refstepcounter{algorithm}\label{alg:wfrfm-revised}
\par\nobreak\vspace{0.35em}
\noindent\textbf{Algorithm~\thealgorithm}\quad Revised WFR-FM training workflow

\noindent\rule{\linewidth}{0.4pt}
\par\nobreak\vspace{-0.3em}
\begin{algorithmic}[1]
\Require Marginal measures \(\{\mu_{t_k}\}_{k=0}^K\), bandwidth
\(\sigma\), training batch size \(b\), OET batch size \(B_{\mathrm{OET}}\),
WFR scale \(\delta\), vector field \(\bm{v}_{\bm{\theta}}(\bm{x},t)\), and
growth rate \(g_{\bm{\phi}}(\bm{x},t)\); \(\{\tr,\ann,\cre\}\) denotes
the transport, death, and birth branches, respectively, and
\(\beta\) denotes the branch label.
\For{\(k=0,\ldots,K-1\)}
    \State \(\mu_{0,k}^\perp\gets
    \mu_{t_k}\big|_{\{\bm{x}:\operatorname{dist}(\bm{x},\supp\mu_{t_{k+1}})\geq\pi\delta\}}\)
    \State \(\mu_{1,k}^\perp\gets
    \mu_{t_{k+1}}\big|_{\{\bm{y}:\operatorname{dist}(\bm{y},\supp\mu_{t_k})\geq\pi\delta\}}\)
    \State \(\gamma_k^\star\gets
    \operatorname{OET}(\mu_{t_k},\mu_{t_{k+1}})\) or
    \(\operatorname{mini\text{-}batch\ OET}
    (\mu_{t_k},\mu_{t_{k+1}};B_{\mathrm{OET}})\)
    \State \(\displaystyle
    \Gamma_{0,k}^{\tr}(\bm{x},\bm{y})\gets
    \frac{\gamma_k^\star(\bm{x},\bm{y})}
    {\sum_{\bm{y}'}\gamma_k^\star(\bm{x},\bm{y}')}
    (\mu_{t_k}-\mu_{0,k}^\perp)(\bm{x}),
    \Gamma_{1,k}^{\tr}(\bm{x},\bm{y})\gets
    \frac{\gamma_k^\star(\bm{x},\bm{y})}
    {\sum_{\bm{x}'}\gamma_k^\star(\bm{x}',\bm{y})}
    (\mu_{t_{k+1}}-\mu_{1,k}^\perp)(\bm{y})\)
\EndFor
\Statex \vspace{-0.75em}\textbf{end for}
\While{Training}
    \For{\(k=0,\ldots,K-1\)}
        \State \(\displaystyle
        (a_{\tr,k},a_{\ann,k},a_{\cre,k})\gets
        \bigl(\Gamma_{0,k}^{\tr}(Z),
        \mu_{0,k}^\perp(X),\mu_{1,k}^\perp(X)\bigr),\)
        \(q_k(Z)\gets a_{\tr,k}+a_{\ann,k}+a_{\cre,k}\)
        \State Draw \(b\) samples according to
        \(\displaystyle
        \left\{\begin{array}{@{}l@{}}
        \beta^{(k)}\sim
        \operatorname{Cat}\!\left(
        \dfrac{(a_{\tr,k},a_{\ann,k},a_{\cre,k})}{q_k(Z)}\right),\\[-0.15em]
        \bm{z}^{(k)}\mid\beta^{(k)}\sim
        \left\{\begin{array}{@{}l@{\qquad}l@{}}
        \Gamma_{0,k}^{\tr}/a_{\tr,k},
        &\beta^{(k)}=\tr,\\
        \mu_{0,k}^\perp/a_{\ann,k}\ \text{or}\
        \mu_{1,k}^\perp/a_{\cre,k},
        &\beta^{(k)}=\ann\ \text{or}\ \cre.
        \end{array}\right.
        \end{array}\right.\)
        \State \(\displaystyle
        (m_0^{(k)},m_1^{(k)})\gets
        \left\{\begin{array}{@{}l@{\qquad}l@{}}
        \left(1,
        \dfrac{\Gamma_{1,k}^{\tr}(\bm{z}^{(k)})}
        {\Gamma_{0,k}^{\tr}(\bm{z}^{(k)})}\right),
        &\beta^{(k)}=\tr,\\
        (1,0)\ \text{or}\ (0,1),
        &\beta^{(k)}=\ann\ \text{or}\ \cre.
        \end{array}\right.\)
        \State \(\Delta t_k\gets t_{k+1}-t_k,\)
        \(t\sim\mathcal U(0,1),\) and
        \(t^{(k)}\gets t_k+\Delta t_k t\)
        \State \(\displaystyle
        m_t^{(k)}\gets
        \left\{\begin{array}{@{}l@{\qquad}l@{}}
        A^{(k)}t^2-2B^{(k)}t+m_0^{(k)},
        &\beta^{(k)}=\tr,\qquad
        \bigl(A^{(k)},B^{(k)},\bm{\omega}_0^{(k)}
        \text{ calculated from }\eqref{eq:travelling-dirac}\text{--}\eqref{eq:AB}\bigr),\\
        m_0^{(k)}(1-t)^2\ \text{or}\ m_1^{(k)}t^2,
        &\beta^{(k)}=\ann\ \text{or}\ \cre.
        \end{array}\right.\)
        \State \(\displaystyle
        \bm{\eta}_t^{(k)}\gets
        \left\{\begin{array}{@{}l@{\qquad}l@{}}
        \bm{x}_{t_k}+\bm{\omega}_0^{(k)}
        \int_0^t\frac{\dd s}{m_s^{(k)}},
        &\beta^{(k)}=\tr,\\
        \bm{x}_{t_k}\ \text{or}\ \bm{x}_{t_{k+1}},
        &\beta^{(k)}=\ann\ \text{or}\ \cre.
        \end{array}\right.\)
        \State \(\bm{x}^{(k)}\sim
        \mathcal N(\bm{\eta}_t^{(k)},\sigma^2\Id)\)
        \State \(\displaystyle
        (\bm{u}^{(k)},g^{(k)})\gets
        \left\{\begin{array}{@{}l@{\qquad}l@{}}
        \left(
        \dfrac{\bm{\omega}_0^{(k)}}{m_t^{(k)}\Delta t_k},
        \dfrac{\partial_t m_t^{(k)}}{m_t^{(k)}\Delta t_k}
        \right),
        &\beta^{(k)}=\tr,\\
        \left(
        \bm{0},
        \dfrac{\partial_t m_t^{(k)}}{m_t^{(k)}\Delta t_k}
        \right),
        &\beta^{(k)}\in\{\ann,\cre\}.
        \end{array}\right.\)
        \State \(m^{(k)}\gets \Delta t_k q_k(Z)m_t^{(k)}\)
    \EndFor
    \State Concatenate
    \(\{\bm{x}^{(k)},t^{(k)},\bm{u}^{(k)},g^{(k)},m^{(k)}\}_{k=0}^{K-1}\)
    into \(\{\bm{x}^{\mathrm c},t^{\mathrm c},\bm{u}^{\mathrm c},
    g^{\mathrm c},m^{\mathrm c}\}\)
    \State \(\mathcal L_{\mathrm{CUFM}}(\bm{\theta},\bm{\phi})\gets
    \bigl(\|\bm{v}_{\bm{\theta}}(\bm{x}^{\mathrm c},t^{\mathrm c})
    -\bm{u}^{\mathrm c}\|_2^2
    +\kappa_{\mathrm{FM}}|g_{\bm{\phi}}(\bm{x}^{\mathrm c},t^{\mathrm c})
    -g^{\mathrm c}|^2\bigr)m^{\mathrm c}\)
    \State \((\bm{\theta},\bm{\phi})\gets
    \operatorname{Update}\bigl((\bm{\theta},\bm{\phi}),
    \nabla_{\bm{\theta},\bm{\phi}}
    \mathcal L_{\mathrm{CUFM}}(\bm{\theta},\bm{\phi})\bigr)\)
\EndWhile
\State \Return \(\bm{v}_{\bm{\theta}}\) and \(g_{\bm{\phi}}\)
\end{algorithmic}
\end{minipage}
\endgroup
\end{algorithm}

\subsection{Simulated-data experiment}
\label{subsec:toy-experiment}
\begin{figure}[!p]
\centering
\vspace*{\fill}
\includegraphics[width=0.90\textwidth]{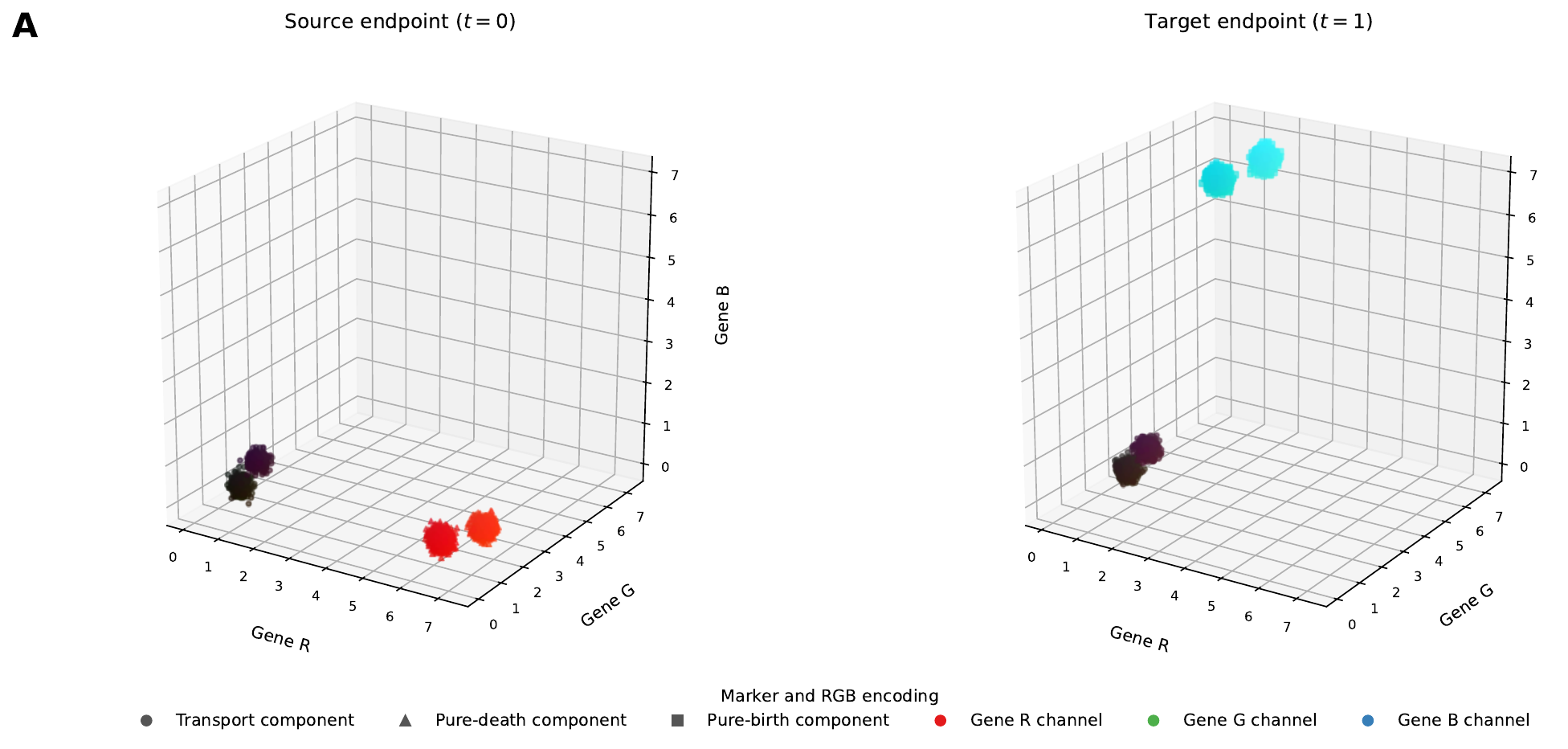}
\par\vspace{0.25em}
\includegraphics[width=0.88\textwidth]{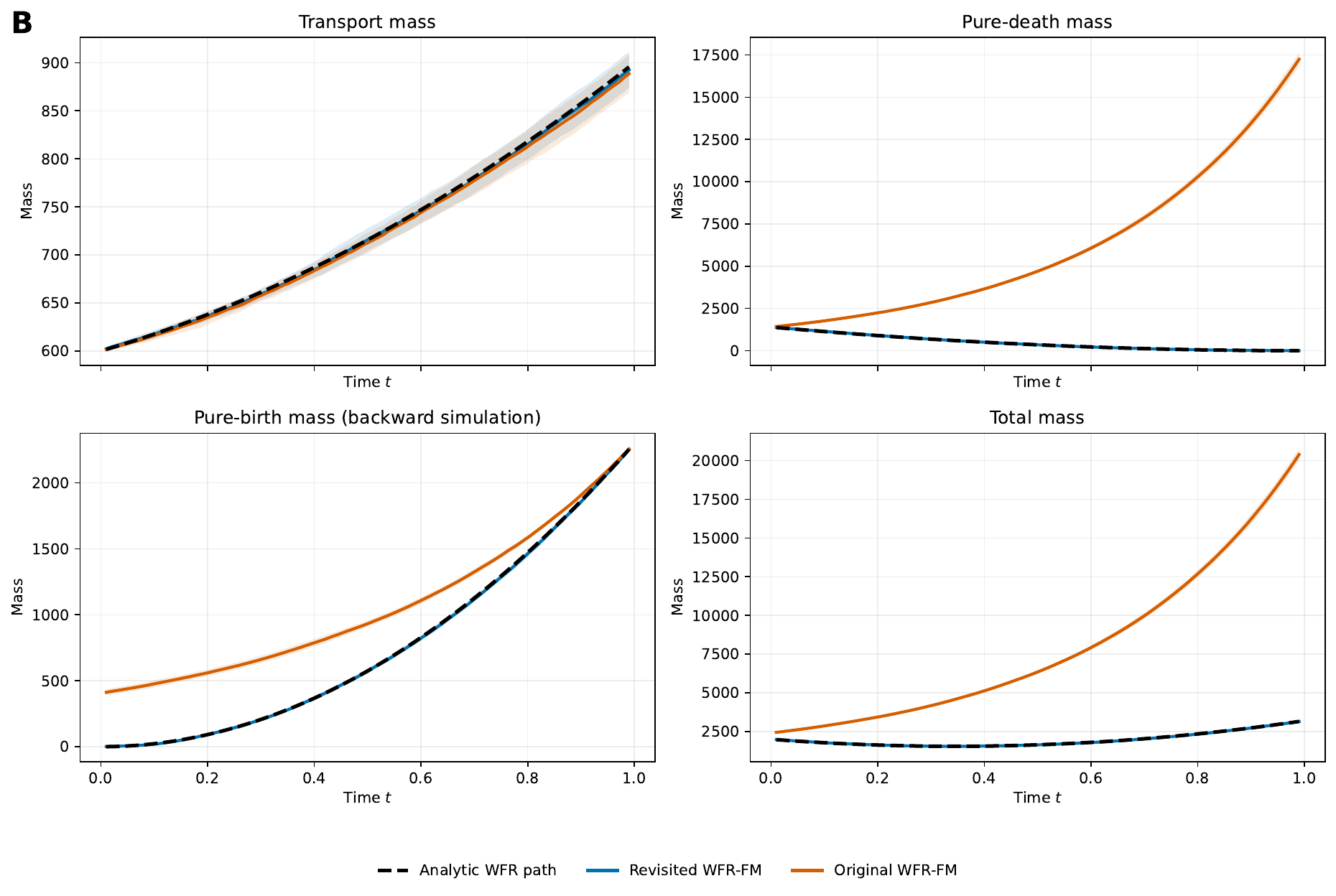}
\caption{Results on the simulated data. \textbf{A}: Endpoint samples, with
RGB values encoding the three gene-expression coordinates; circles denote
the transport component, triangles the pure-death component, and squares
the pure-birth component. \textbf{B}: Componentwise and total mass
reconstruction over 30 independent simulations. Solid curves and shaded
regions show the mean and one standard deviation, respectively. The dashed
black curves are the reference WFR path; the blue and orange curves are
revisited and original WFR-FM, respectively.}
\label{fig:simulated-data-experiment}
\vspace*{\fill}
\end{figure}

To illustrate recovery of a dynamic unbalanced optimal-transport path, we
apply Algorithm~\ref{alg:wfrfm-revised}, with conditional bandwidth
\(\sigma=0.05\), to two endpoint distributions (i.e., $K=1$) on \(X=\R^3\). The three
coordinates are interpreted as simulated gene-expression values. Each observed
cell has unit mass. Each component is sampled from two equally weighted
Gaussian clusters with covariance \(0.12^2\Id\); negative coordinates are
clipped to zero (see Fig.~\ref{fig:simulated-data-experiment}A). The component sizes and cluster centers are listed in
Table~\ref{tab:toy-distributions}. Hyperparameters are listed in
Table~\ref{tab:experimental-settings}.

\begin{table}[htbp]
\centering
\small
\begin{tabular}{@{}clcc@{}}
\toprule
Endpoint & Component & Number of cells & Cluster centers \\
\midrule
\(t=0\) & transport
& \(600\) & \((0.8,0.8,0.4)\), \((1.5,0.5,1.2)\) \\
\(t=0\) & pure death
& \(1400\) & \((6.5,0.5,0.5)\), \((7.0,1.5,0.5)\) \\
\(t=1\) & transport
& \(900\) & \((1.4,1.1,0.8)\), \((2.1,0.9,1.5)\) \\
\(t=1\) & pure birth
& \(2300\) & \((0.5,6.5,6.0)\), \((1.5,7.0,6.5)\) \\
\bottomrule
\end{tabular}
\caption{Distributional specification of the simulated three-gene data.}
\label{tab:toy-distributions}
\end{table}

Thus the endpoint masses are \(\mu_0(X)=2000\) and \(\mu_1(X)=3200\), respectively. We set
\(\delta=1\), so the distance cutoff is \(\pi\). The minimum distances from
the pure-death and pure-birth components to the opposite endpoint supports
are \(3.775\) and \(7.055\), respectively, both exceeding the cutoff. The
geometric classification gives source and target transport masses \(\Gamma_0^{\tr}(Z)=600\) and
\(\Gamma_1^{\tr}(Z)=900\), a pure-death mass \(\mu_0^\perp(X)=1400\), and a pure-birth mass \(\mu_1^\perp(X)=2300\).
Figure~\ref{fig:simulated-data-experiment}A shows the endpoint samples.

We compare original WFR-FM with revisited WFR-FM. All other
experimental settings are identical. For evaluation, transport and pure-death particles are simulated forward
from \(t=0\). A pure-birth path has zero mass at \(t=0\), so it cannot be
initialized there by ordinary particle replication. We instead simulate
this component backward from its observed pure-birth endpoint at \(t=1\) to
\(t=0\); this uses no intermediate ground-truth state. To assess the accuracy of the compared methods,  
we compute the total mass $\rho_t(X)$ by summing the closed-form weighted-Dirac WFR masses
over the transport plan and adding the exact one-sided masses; this serves as the reference solution for the total mass of the system at time $t$. The particle trajectories are generated by simulating the transport, birth and death processes through the learned velocity and growth field, using time step \(h=0.002\). Figure~\ref{fig:simulated-data-experiment}B
reports the mean and one-standard-deviation bandwidth plot of the considered total masses over 30 independent
simulations, together with the reference WFR mass path. At each time, the
total reconstructed mass is the sum of the forward-simulated transport and
pure-death masses and the backward-simulated pure-birth mass. The \textit{analytic}
curves correspond to the total mass plot of the reference solution.

Let \(M_c^\star(t_\ell)\) and \(M_c(t_\ell)\) denote the reference and
mean simulated masses of component \(c\), respectively, where $c\in\{\mathrm{tr},\mathrm{de},\mathrm{bi},\mathrm{all}\}$.
The errors are evaluated at \(N=101\) equally spaced times in
\([10^{-4},1-10^{-4}]\).
We report
\[
\operatorname{NRMSE}_c
=
\frac{\left[N^{-1}\sum_{\ell=1}^N
\bigl(M_c(t_\ell)-M_c^\star(t_\ell)\bigr)^2\right]^{1/2}}
{M_c^{\mathrm{ref}}},
\qquad c\in\{\mathrm{tr},\mathrm{de},\mathrm{bi},\mathrm{all}\},
\]
where \(\mathrm{de}\) and \(\mathrm{bi}\) denote pure death and pure birth,
and the reference masses are \(M_{\mathrm{tr}}^{\mathrm{ref}}=900\),
\(M_{\mathrm{de}}^{\mathrm{ref}}=1400\), \(M_{\mathrm{bi}}^{\mathrm{ref}}=2300\), and
\(M_{\mathrm{all}}^{\mathrm{ref}}=3200\). The results are summarized in
Table~\ref{tab:toy-mass-errors}. Both models recover the transport component
accurately. Revisited WFR-FM reduces the pure-death, pure-birth, and overall
errors from \(5.390\times10^{0}\), \(1.471\times10^{-1}\), and
\(2.400\times10^{0}\) to \(2.908\times10^{-3}\), \(1.832\times10^{-3}\),
and \(2.168\times10^{-3}\), respectively. These errors have a direct
branchwise explanation. Along the simulated pure-death characteristics,
original WFR-FM predicts a positive mean growth rate through automatic generalization,  increasing from
approximately \(2.28\) at \(t=0\) to \(2.74\) near \(t=1\), so this component
proliferates rather than vanishes. On the pure-birth characteristics, its
backward reconstruction retains approximately \(406\) units of mass near
\(t=0\), rather than vanishing; the same excess therefore appears in the
total-mass curve. Thus, omitting the pure-death and pure-birth components
leaves the learned fields unconstrained on most of the endpoint mass in this
example and prevents reconstruction of the full WFR path.

\begingroup
\setlength{\intextsep}{0pt}
\setlength{\abovecaptionskip}{4pt}
\begin{table}[H]
\centering
\small
\begin{tabular}{@{}lcc@{}}
\toprule
& \multicolumn{2}{c}{Mass-trajectory NRMSE} \\
\cmidrule(lr){2-3}
Component & Original WFR-FM & Revisited WFR-FM \\
\midrule
Transport & \(1.543\times10^{-3}\) & \(1.805\times10^{-3}\) \\
Pure death & \(5.390\times10^{0}\) & \(2.908\times10^{-3}\) \\
Pure birth & \(1.471\times10^{-1}\) & \(1.832\times10^{-3}\) \\
Overall & \(2.400\times10^{0}\) & \(2.168\times10^{-3}\) \\
\bottomrule
\end{tabular}
\caption{Mass-trajectory NRMSEs in the simulated-data experiment. Each branch
is normalized by its corresponding endpoint mass, and the overall error is
normalized by the total target mass.}
\label{tab:toy-mass-errors}
\end{table}
\endgroup

\begin{figure}[!htbp]
\centering
\includegraphics[width=\linewidth]{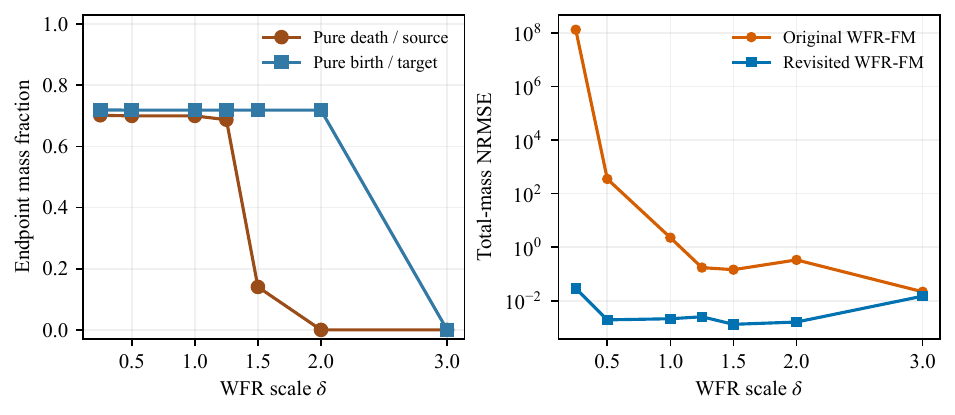}
\caption{Sensitivity to \(\delta\) on fixed endpoint data. Left: singular
mass fractions at each endpoint. Right: median total-mass NRMSE over
three training seeds for each method, shown on a logarithmic scale.}
\label{fig:delta-sensitivity}
\end{figure}

\clearpage
\textbf{Effect of \(\delta\).}
To examine the influence of \(\delta\), we repeat the comparison at
\(\delta\in\{0.25,0.5,1,1.25,1.5,2,3\}\), using the same
2000 source cells and 3200 target cells, with all other hyperparameters fixed.
For each \(\delta\), we train each method with three random seeds.
The reference total-mass curve is recomputed from the OET solution
for each \(\delta\).
Figure~\ref{fig:delta-sensitivity} and Table~\ref{tab:delta-sensitivity}
show how the endpoint masses are reassigned as the distance cutoff increases.
As more source--target pairs fall within the distance cutoff
\(\pi\delta\), the pure-birth and pure-death masses decrease.
In this experiment, pure death vanishes at \(\delta=2\). At \(\delta=3\),
all endpoint mass belongs to the transport component. For the tested values from
\(0.5\) to \(2\), revisited WFR-FM has a mean total-mass NRMSE ranging
from \(1.581\times10^{-3}\) to \(2.491\times10^{-3}\).

\begin{table}[!htbp]
\vspace*{1.5\baselineskip}
\centering
\small
\setlength{\tabcolsep}{6pt}
\begin{tabular}{@{}ccccc@{}}
\toprule
$\delta$ & \shortstack{Pure-death\\mass} & \shortstack{Pure-birth\\mass}
& \shortstack{Original WFR-FM\\NRMSE}
& \shortstack{Revisited WFR-FM\\NRMSE}\\
\midrule
0.25 & 1404 & 2303 & $(8.826\pm7.642)\times10^{7}$ & $(2.929\pm0.349)\times10^{-2}$\\
0.50 & 1400 & 2300 & $(2.624\pm1.850)\times10^{2}$ & $(2.369\pm0.773)\times10^{-3}$\\
1.00 & 1400 & 2300 & $(2.207\pm0.238)\times10^{0}$ & $(2.024\pm0.233)\times10^{-3}$\\
1.25 & 1375 & 2300 & $(1.806\pm0.265)\times10^{-1}$ & $(2.491\pm0.784)\times10^{-3}$\\
1.50 & 281 & 2300 & $(1.427\pm0.124)\times10^{-1}$ & $(1.581\pm0.687)\times10^{-3}$\\
2.00 & 0 & 2300 & $(3.315\pm0.557)\times10^{-1}$ & $(1.626\pm0.130)\times10^{-3}$\\
3.00 & 0 & 0 & $(2.129\pm0.497)\times10^{-2}$ & $(2.350\pm2.249)\times10^{-2}$\\
\bottomrule
\end{tabular}
\caption{Component masses and total-mass NRMSE (mean $\pm$ sample standard
deviation over three training seeds). Each cell has unit mass.}
\label{tab:delta-sensitivity}
\end{table}

\clearpage
\section{Mean-flow extension}
\label{sec:extensions}

The complete semi-coupling formulation extends to WFR mean-flow matching (WFR-MFM) as follows. The mean-flow formulation of \cite{wfrmfm} parameterizes finite-horizon
updates directly through fields defined over a finite time interval. By
avoiding step-by-step numerical integration, it can accelerate inference
for large-scale data. Along a characteristic \(\bm{x}_\tau\) with $\bm{x}_t=\bm{x}$, for \(t<T\),
define
\begin{equation}
\bm{v}(\bm{x},t,T)
=\frac{1}{T-t}\int_t^T\bm{u}_\tau(\bm{x}_\tau)\,\dd\tau,
\qquad
h(\bm{x},t,T)
=\frac{1}{T-t}\int_t^Tg_\tau(\bm{x}_\tau)\,\dd\tau.
\label{eq:mean-flow-variables}
\end{equation}
They give the direct update
\begin{equation}
\bm{x}_T=\bm{x}_t+(T-t)\bm{v}(\bm{x}_t,t,T),
\qquad
m_T=m_t\exp\bigl((T-t)h(\bm{x}_t,t,T)\bigr).
\label{eq:mean-flow-update}
\end{equation}
Differentiating the defining integrals with respect to their initial time
gives the identities used for training:
\begin{equation}
\begin{aligned}
\bm{v}(\bm{x},t,T)
&=\bm{u}_t(\bm{x})+(T-t)
\left[\partial_t\bm{v}(\bm{x},t,T)
+(\nabla_{\bm{x}}\bm{v}(\bm{x},t,T))\bm{u}_t(\bm{x})\right],\\
h(\bm{x},t,T)
&=g_t(\bm{x})+(T-t)
\left[\partial_th(\bm{x},t,T)
+\nabla_{\bm{x}}h(\bm{x},t,T)\cdot\bm{u}_t(\bm{x})\right].
\end{aligned}
\label{eq:mean-flow-derivative-identities}
\end{equation}

This machinery is independent of the particular formula used to construct
the endpoint semi-coupling. We may therefore use any conditional measure \(q\)
dominating both endpoint semi-couplings, together with the instantaneous
conditional targets \(\bm{u}_t(\bm{x}\mid\bm{z})\) and
\(g_t(\bm{x}\mid\bm{z})\), and define
\begin{equation}
\begin{aligned}
\bm{v}^{\mathrm{tar}}_{\bm\theta}(\bm{x},t,T\mid\bm{z})
&:=\bm{u}_t(\bm{x}\mid\bm{z})+(T-t)
\left[\partial_t\bm{v}_{\bm\theta}
+(\nabla_{\bm{x}}\bm{v}_{\bm\theta})
\bm{u}_t(\bm{x}\mid\bm{z})\right],\\
h^{\mathrm{tar}}_{\bm\phi}(\bm{x},t,T\mid\bm{z})
&:=g_t(\bm{x}\mid\bm{z})+(T-t)
\left[\partial_th_{\bm\phi}
+\nabla_{\bm{x}}h_{\bm\phi}\cdot
\bm{u}_t(\bm{x}\mid\bm{z})\right],
\end{aligned}
\label{eq:conditional-mean-flow-targets}
\end{equation}
where the network arguments are \((\bm{x},t,T)\) in every derivative. The
conditional mean-flow objective is then
\begin{equation}
\begin{aligned}
\mathcal L_{\mathrm{CMFM}}(\bm\theta,\bm\phi)
=  q(Z)\E_{\substack{t<T,\,(t,T)\sim D,\,\bm z\sim \tilde{q},\,
\bm x\sim \widetilde\rho_t(\cdot\mid\bm z)}}
& \Big[\|\bm v_{\bm\theta}(\bm x,t,T)
-\operatorname{sg}(\bm v^{\mathrm{tar}}_{\bm\theta}
(\bm x,t,T\mid\bm z))\|_2^2\\
&\hspace*{-6em}+\kappa_{\mathrm{FM}}|h_{\bm\phi}(\bm x,t,T)
-\operatorname{sg}(h^{\mathrm{tar}}_{\bm\phi}
(\bm x,t,T\mid\bm z))|^2\Big]m_t(\bm z),
\end{aligned}
\label{eq:complete-mean-flow-loss}
\end{equation}
where \(\operatorname{sg}\) denotes stop-gradient, and $D$ is some distribution for $(t,T)$ pair. The targets are obtained from the derivative identities rather than by time-averaging individual
conditional trajectories. Under the positivity assumptions of
\cite[Theorem~4.1 and Remark~4.2]{wfrmfm}, the conditional-to-marginal
regression result remains valid, provided that \(q\) is independent of
\((\bm{x},t,T)\).

\section{Conclusion}

We have refined the theoretical and computational construction underlying
WFR flow matching. Starting from an optimal entropy-transport plan, the
 endpoint Lebesgue decompositions separate the transported mass from the
one-sided singular residuals. Adding the latter as death and birth
components produces a complete optimal semi-coupling whose marginals recover
the full endpoint measures.

Using this complete pair as the basis of the conditional construction yields
a complete semi-coupling formulation of WFR flow matching. Any conditional
measure dominating both endpoint semi-couplings can be used, while the
three-branch measure provides a useful specialization that represents the
transported mass and the two one-sided residuals explicitly. The corresponding
conditional paths retain the exact weighted-Dirac WFR dynamics and share the
same simulation-free regression principle.

We also consider the corresponding revision in the mean-flow inference approach. The overall analysis and revised algorithm put the WFR-FM workflow on a solid mathematical footing.

\section*{Acknowledgements}
T.L. acknowledges the support of the National Key R\&D Program of China under grant 2021YFA1003301, and the National Science Foundation of China under grant 12288101.

\appendix
\section*{Appendix}

\section{Proof of Theorem~\ref{thm:complete-semicoupling-main}}
\label{sec:corrected-semicoupling}

\paragraph{The homogeneous OET result used below.}
We recall the part of \cite[Theorem~5.8]{liero2018optimal} needed in the
proof. Let \(Y_i=X\times[0,\infty)\), \(Y=Y_0\times Y_1\), and write
\(\bm{y}=(\bm{x}_0,r_0;\bm{x}_1,r_1)\). Define $\pi_{\bm{x}_i}(\bm{y})=\bm{x}_i$ for $i=0,1$. Following
\cite[Section~5.2]{liero2018optimal}, set
\(\mathcal M_2(Y):=\{\alpha\in\Mplus(Y):
\int_Y(r_0^2+r_1^2)\,\alpha(\dd \bm{y})<\infty\}\). For
\(\alpha\in\mathcal M_2(Y)\), define the 2-homogeneous marginal measures
\(h_i^2(\alpha):=(\pi_{\bm{x}_i})_\#(r_i^2\alpha)\), \(i=0,1\). We then set
\(\mathcal H_{\leq}^2(\mu_0,\mu_1)
:=\{\alpha\in\mathcal M_2(Y):h_i^2(\alpha)\leq\mu_i,\ i=0,1\}\) and
\(\mathcal H_=^2(\mu_0,\mu_1)
:=\{\alpha\in\mathcal M_2(Y):h_i^2(\alpha)=\mu_i,\ i=0,1\}\).
In the logarithmic WFR specialization, set
\begin{equation}\label{eq:Jdelta}
\mathscr J_\delta(\alpha)
:=2\delta^2\int_Y
\left[r_0^2+r_1^2-2r_0r_1
\overline{\cos}\left(\frac{\|\bm{x}_1-\bm{x}_0\|_2}{2\delta}\right)\right]
\alpha(\dd \bm{y}).
\end{equation}
By \cite[Theorem~5.8 with $p=2$]{liero2018optimal}, one obtains
\begin{equation}
\begin{aligned}
\WFR_\delta^2(\mu_0,\mu_1)
&=\min_{\alpha\in\mathcal H_{\leq}^2(\mu_0,\mu_1)}
\left\{\mathscr J_\delta(\alpha)
+2\delta^2\sum_{i=0}^1
\bigl(\mu_i-h_i^2(\alpha)\bigr)(X)\right\}\\
&=\min_{\alpha\in\mathcal H_=^2(\mu_0,\mu_1)}
\mathscr J_\delta(\alpha),
\end{aligned}\label{eq:A1}
\end{equation}
and the plan
\(
\bigl(\bm{x}_0,\sqrt{w_0(\bm{x}_0)};\bm{x}_1,\sqrt{w_1(\bm{x}_1)}\bigr)_\#
\gamma^\star
\) realizes the first
\(\mathcal H_{\leq}^2\) minimization problem in this identity.

\begin{proof}
Define the lifting maps corresponding to the regular and singular components:
{\small
\[
S_{\reg}(\bm{x}_0,\bm{x}_1):=(\bm{x}_0,\sqrt{w_0(\bm{x}_0)};\bm{x}_1,\sqrt{w_1(\bm{x}_1)}),\,\,
S_0^\perp(\bm{x}_0,\bm{x}_1):=(\bm{x}_0,1;\bm{x}_1,0),\,\,
S_1^\perp(\bm{x}_0,\bm{x}_1):=(\bm{x}_0,0;\bm{x}_1,1).
\]
}
The corresponding lifted measures are
\begin{equation}
\alpha_{\reg}:=(S_{\reg})_\#\gamma^\star,\qquad
\alpha_0^\perp:=(S_0^\perp)_\#(\mu_0^\perp\otimes\nu_1),\qquad
\alpha_1^\perp:=(S_1^\perp)_\#(\nu_0\otimes\mu_1^\perp).
\label{eq:compact-homogeneous-components-new}
\end{equation}
We first verify the homogeneous marginals. Recalling \(\eta_i=(\pi_i)_\#\gamma^\star\) and writing
\(\bm{z}=(\bm{x}_0,\bm{x}_1)\in Z\), for
\(\varphi\in C_b(X)\), the regular source component satisfies
\begin{align*}
\int_X\varphi(\bm{x})\,h_0^2(\alpha_{\reg})(\dd \bm{x})
&=\int_Y\varphi(\pi_{\bm{x}_0}(\bm{y}))r_0^2\,\alpha_{\reg}(\dd \bm{y})\\
&=\int_Z\varphi\!\big(\pi_{\bm{x}_0}(S_{\reg}(\bm{z}))\big)
\big(\pi_{r_0}(S_{\reg}(\bm{z}))\big)^2\gamma^\star(\dd \bm{z})\\
&=\int_Z\varphi(\bm{x}_0)w_0(\bm{x}_0)\,\gamma^\star(\dd \bm{x}_0,\dd \bm{x}_1)\\
&=\int_X\varphi(\bm{x})w_0(\bm{x})\,\eta_0(\dd \bm{x})
=\int_X\varphi(\bm{x})\,\mu_0^{\ac}(\dd \bm{x}).
\end{align*}
The same push-forward calculation gives the regular target identity for $h_1^2$ and $\mu_1^{\ac}$. For
the residual lifts, the identities follow directly from $(r_0,r_1)=(1,0)$ or \((0,1)\). Thus the six identities can be summarized as:
\begin{equation}
(h_0^2(\alpha_{\reg}),h_1^2(\alpha_{\reg}))=(\mu_0^{\ac},\mu_1^{\ac}),\;
(h_0^2(\alpha_0^\perp),h_1^2(\alpha_0^\perp))=(\mu_0^\perp,0),\;
(h_0^2(\alpha_1^\perp),h_1^2(\alpha_1^\perp))=(0,\mu_1^\perp).
\label{eq:compact-homogeneous-marginals-new}
\end{equation}
Consequently, \(\alpha^\star:=\alpha_{\reg}+\alpha_0^\perp+
\alpha_1^\perp\) satisfies \(h_i^2(\alpha^\star)=\mu_i\), \(i=0,1\).

The regular component has the cost
\begin{equation}
\begin{aligned}
\mathscr J_\delta(\alpha_{\reg})
=2\delta^2\int_Z\Big[&w_0(\bm{x}_0)+w_1(\bm{x}_1)
-2\sqrt{w_0(\bm{x}_0)w_1(\bm{x}_1)}\cdot\overline{\cos}\Big(
\frac{\|\bm{x}_1-\bm{x}_0\|_2}{2\delta}\Big)\Big]
\gamma^\star(\dd \bm{x}_0,\dd \bm{x}_1),
\end{aligned}
\label{eq:compact-regular-cost}
\end{equation}
while the singular components satisfy
\begin{equation}
\mathscr J_\delta(\alpha_0^\perp)=2\delta^2\mu_0^\perp(X),
\qquad
\mathscr J_\delta(\alpha_1^\perp)=2\delta^2\mu_1^\perp(X)
\label{eq:compact-residual-costs}
\end{equation}
by the definition of $\overline{\cos}(\cdot)$. By \eqref{eq:A1},  \(\alpha_{\reg}\) realizes the
\(\mathcal H_{\leq}^2\) minimization problem displayed above with the penalty
term
\(2\delta^2[\mu_0^\perp(X)+\mu_1^\perp(X)]\), which is precisely \(\mathscr J_\delta(\alpha_0^\perp)+
\mathscr J_\delta(\alpha_1^\perp)\) by \eqref{eq:compact-residual-costs}.
 Hence the linearity of
\(\mathscr J_\delta\) shows that the exact-marginal plan \(\alpha^\star\)
attains the same optimal value. It therefore minimizes the
\(\mathcal H_=^2\) problem, and
\begin{equation}
\mathscr J_\delta(\alpha^\star)=\WFR_\delta^2(\mu_0,\mu_1).
\label{eq:compact-homogeneous-optimality-new}
\end{equation}

Let
\(T(\bm{x}_0,r_0;\bm{x}_1,r_1)=(\bm{x}_0,\bm{x}_1)\) and define
\(\Gamma_i^\alpha:=T_\#(r_i^2\alpha)\). For example, if
\(f\in C_b(Z)\), then
\begin{align}
\int_Z f(\bm{z})\,\Gamma_0^{\alpha_{\reg}}(\dd \bm{z})
&=\int_Y f(T(\bm{y}))r_0(\bm{y})^2\,\alpha_{\reg}(\dd \bm{y})\notag\\
&=\int_Z f(\bm{x}_0,\bm{x}_1)w_0(\bm{x}_0)\,
\gamma^\star(\dd \bm{x}_0,\dd \bm{x}_1).
\label{eq:representative-projection}
\end{align}
Applying the same calculation to the remaining components gives
\begin{equation}
\begin{gathered}
\Gamma_0^{\alpha_{\reg}}=(w_0\circ\pi_0)\gamma^\star,\qquad
\Gamma_1^{\alpha_{\reg}}=(w_1\circ\pi_1)\gamma^\star,\\[-0.1em]
\Gamma_0^{\alpha_0^\perp}=\mu_0^\perp\otimes\nu_1,\quad
\Gamma_1^{\alpha_0^\perp}=0,\qquad
\Gamma_0^{\alpha_1^\perp}=0,\quad
\Gamma_1^{\alpha_1^\perp}=\nu_0\otimes\mu_1^\perp.
\end{gathered}
\label{eq:compact-projected-components-new}
\end{equation}
Summing these projected components gives explicitly
\begin{align*}
\Gamma_0^{\alpha^\star}
=(w_0\circ\pi_0)\gamma^\star+\mu_0^\perp\otimes\nu_1
=\Gamma_0^\star, \qquad
\Gamma_1^{\alpha^\star}
=(w_1\circ\pi_1)\gamma^\star+\nu_0\otimes\mu_1^\perp
=\Gamma_1^\star.
\end{align*}
Moreover,
\((\pi_i)_\#\Gamma_i^{\alpha^\star}=h_i^2(\alpha^\star)=\mu_i\).
 This completes the proof of  the part \((\Gamma_0^\star,\Gamma_1^\star)\in\Gamma(\mu_0,\mu_1)\).

We finally compare the projected and homogeneous costs. For
\(\alpha\in\mathcal M_2(Y)\), define \(\lambda_\alpha=T_\#\alpha\). If
\(\lambda_\alpha(A)=0\), then \(\alpha(T^{-1}(A))=0\), whence
\(\Gamma_i^\alpha(A)=0\); thus the Radon--Nikodym densities 
\(m_i=\dd\Gamma_i^\alpha/\dd\lambda_\alpha\) are well-defined.  
For \(\mathcal G:=\{T^{-1}(B):B\in\mathcal B(Z)\}\),
since \(m_i\) is $\mathcal B(Z)$-measurable, the function \(m_i\circ T\) is
\(\mathcal G\)-measurable, and for every \(B\in\mathcal B(Z)\),
\begin{align*}
\int_{T^{-1}(B)}(m_i\circ T)\,\dd\alpha
&=\int_Bm_i\,\dd\lambda_\alpha
=\Gamma_i^\alpha(B)
=\int_{T^{-1}(B)}r_i^2\,\dd\alpha.
\end{align*}
This implies that
\[
m_i\circ T=\mathbb E_\alpha[r_i^2\mid\mathcal G]
\qquad\alpha\text{-a.e.}
\]
by taking the conditional expectation with respect to the finite measure $\alpha$ (equivalently, after normalization). Conditional Cauchy--Schwarz gives
\[
\mathbb E_\alpha[r_0r_1\mid\mathcal G]
\leq\sqrt{\mathbb E_\alpha[r_0^2\mid\mathcal G]\,
\mathbb E_\alpha[r_1^2\mid\mathcal G]}
=\sqrt{(m_0\circ T)(m_1\circ T)}.
\]
Writing
\(\chi(\bm{z})=\overline{\cos}(\|\bm{x}_1-\bm{x}_0\|_2/(2\delta))\), the function
\(\chi\circ T\) is nonnegative and \(\mathcal G\)-measurable. Conditioning
the homogeneous action in \eqref{eq:Jdelta} yields
\begin{align*}
\mathscr J_\delta(\alpha)
&=2\delta^2\int_Y\mathbb E_\alpha\!\left[
r_0^2+r_1^2-2(\chi\circ T)r_0r_1\mid\mathcal G\right]\alpha(\dd \bm{y})\\
&\geq2\delta^2\int_Y
\left[(m_0\circ T)+(m_1\circ T)
-2(\chi\circ T)\sqrt{(m_0\circ T)(m_1\circ T)}\right]\alpha(\dd \bm{y})\\
&=2\delta^2\int_Z
\left[m_0+m_1-2\chi\sqrt{m_0m_1}\right]\lambda_\alpha(\dd \bm{z})\\
&=J_\delta(\Gamma_0^\alpha,\Gamma_1^\alpha).
\end{align*}
Applying this inequality to \(\alpha^\star\), and using the exact marginals
and \eqref{eq:compact-homogeneous-optimality-new}, gives
\[
\WFR_\delta^2(\mu_0,\mu_1)
\leq J_\delta(\Gamma_0^\star,\Gamma_1^\star)
\leq\mathscr J_\delta(\alpha^\star)
=\WFR_\delta^2(\mu_0,\mu_1).
\]
Thus \((\Gamma_0^\star,\Gamma_1^\star)\) is an optimal semi-coupling.
\end{proof}

\section{Proof of Proposition~\ref{prop:singular-residuals}}
\label{sec:singular-residual-proof}

\begin{proof}
We prove the identity only for the $\mu_0^\perp$  case; the proof for the  $\mu_1^\perp$  case is analogous. Set
\(M=M_{0,1}^\delta\) for brevity. Finite OET cost implies
\[
\gamma^\star\bigl(\{(\bm{x}_0,\bm{x}_1):\|\bm{x}_1-\bm{x}_0\|_2\geq\pi\delta\}\bigr)=0.
\]
Furthermore, finite marginal KL divergence gives \(\eta_1\ll\mu_1\), and
therefore
\(\gamma^\star(X\times(X\setminus\supp\mu_1))
=\eta_1(X\setminus\supp\mu_1)=0\). By the definition of \(M\),
\(M\times\supp\mu_1\subset
\{(x_0,x_1):\|\bm{x}_1-\bm{x}_0\|_2\geq\pi\delta\}\), while
\(M\times(X\setminus\supp\mu_1)\subset
X\times(X\setminus\supp\mu_1)\). Hence the two preceding null-set
statements yield \(\eta_0(M)=\gamma^\star(M\times X)=0\).
Restricting the Lebesgue decomposition
\(\mu_0=w_0\eta_0+\mu_0^\perp\) to \(M\) consequently yields
\(\mu_0|_M=\mu_0^\perp|_M\). The logarithmic entropy-transport optimality
condition in \cite[Theorem~6.3, Equation~(6.15)]{liero2018optimal}, together
with the discussion following its Theorem~7.20, shows that
\(\mu_0^\perp\) is concentrated on \(M\). Hence
\[
\mu_0^\perp=\mu_0|_{M_{0,1}^\delta}.
\]
Interchanging the two endpoints proves
\(\mu_1^\perp=\mu_1|_{M_{1,0}^\delta}\).
\end{proof}

\section{Proof of Lemma~\ref{lem:dummy-coordinate-invariance}}
\label{sec:dummy-coordinate-proof}

\begin{proof}
The Lebesgue decompositions provide Borel sets \(N_i\subset X\) such that
\begin{equation}\label{eq:NiSet}
\mu_i^\perp(X\setminus N_i)=0,
\qquad
\eta_i(N_i)=0,
\qquad i=0,1.
\end{equation}
We first show that the selected dummy points lie outside the
corresponding singular residual supports. Suppose \(\gamma^\star\neq0\). Since
\((\bar{\bm{x}}_0,\bar{\bm{x}}_1)\in\supp\gamma^\star\), we have
\(\bar{\bm{x}}_i\in\supp\eta_i\). The finite OET objective gives
\(\eta_i\ll\mu_i\), and hence
\(\bar{\bm{x}}_i\in\supp\mu_i\). Therefore,
\[
\operatorname{dist}(\bar{\bm{x}}_0,\supp\mu_1)
\leq\|\bar{\bm{x}}_1-\bar{\bm{x}}_0\|_2<\pi\delta,
\]
and the symmetric inequality holds for \(\bar{\bm{x}}_1\). By
Proposition~\ref{prop:singular-residuals},
\[
\bar{\bm{x}}_0\notin\supp\mu_0^\perp,
\qquad
\bar{\bm{x}}_1\notin\supp\mu_1^\perp.
\]
If \(\gamma^\star=0\), then \(\eta_i=0\) and
\(\mu_i^\perp=\mu_i\). Proposition~\ref{prop:singular-residuals} yields
\(\operatorname{dist}(\supp\mu_0,\supp\mu_1)\geq\pi\delta\); the dummy-point
choice \(\bar{\bm{x}}_0\in\supp\mu_1\) and \(\bar{\bm{x}}_1\in\supp\mu_0\)  gives the same two exclusions.

To prove
\(\Gamma_0^{\tr}\perp\Gamma_0^{\ann}\), it is enough to observe that 
\[
\Gamma_0^{\ann}(Z\setminus E_{\ann})=0,
\qquad
\Gamma_0^{\tr}(E_{\ann})
=\int_{N_0}w_0\,\dd\eta_0=0
\]
by Equation \eqref{eq:NiSet} for \(E_{\ann}:=N_0\times X\). 

Next, set \(E_{\cre}:=X\times N_1\). Since
\(\Gamma_1^{\cre}(Z\setminus E_{\cre})=0\), while
\(\Gamma_0^{\tr}\ll\gamma^\star\) and
\(\gamma^\star(E_{\cre})=\eta_1(N_1)=0\), we obtain
\(\Gamma_0^{\tr}\perp\Gamma_1^{\cre}\).
Finally, set \(E_0:=\{\bar{\bm{x}}_0\}\times X\). The preceding exclusion
gives \(\mu_0^\perp(\{\bar{\bm{x}}_0\})=0\), and therefore
\[
\Gamma_1^{\cre}(Z\setminus E_0)=0,
\qquad
\Gamma_0^{\ann}(E_0)
=\mu_0^\perp(\{\bar{\bm{x}}_0\})=0.
\]
Thus \(\Gamma_0^{\ann}\perp\Gamma_1^{\cre}\), which proves the asserted
pairwise mutual singularity.

It remains to verify dummy-coordinate invariance. We compute the two
one-sided CUFM loss contributions separately. For \(0<t<1\), define
\begin{align}
\ell_t^{\ann}(\bm{x})
&:=
\|\bm{v}_{\bm{\theta}}(t,\bm{x})\|_2^2
+\kappa_{\mathrm{FM}}
\left|g_{\bm{\phi}}(t,\bm{x})+\frac{2}{1-t}\right|^2,
\notag\\[-0.1em]
\ell_t^{\cre}(\bm{x})
&:=
\|\bm{v}_{\bm{\theta}}(t,\bm{x})\|_2^2
+\kappa_{\mathrm{FM}}
\left|g_{\bm{\phi}}(t,\bm{x})-\frac{2}{t}\right|^2.
\label{eq:one-sided-loss-integrands}
\end{align}
For the pure-death part,
\(m_t=(1-t)^2\), \(\bm{\eta}_t=\bm{x}_0\),
\(\bm{u}_t=\bm{0}\), and \(g_t=-2/(1-t)\). For either choice of $q$ in  \eqref{eq:symmetric-conditional-measure} or \eqref{eq:three-branch-conditional-measure}, its contribution to the CUFM loss is
\begin{align}
\mathcal L_{\ann}(\bar{\bm{x}}_1)
&=
\int_0^1\int_{X\times X}\int_X
\ell_t^{\ann}(\bm{x})(1-t)^2
\mathcal N(\bm{x}\mid\bm{x}_0,\sigma^2\Id)\,\dd\bm{x}\,
(\mu_0^\perp\otimes\delta_{\bar{\bm{x}}_1})
(\dd\bm{x}_0,\dd\bm{x}_1)\dd t
\notag\\
&=
\int_0^1\int_X\int_X
\ell_t^{\ann}(\bm{x})(1-t)^2
\mathcal N(\bm{x}\mid\bm{x}_0,\sigma^2\Id)\,\dd\bm{x}\,
\mu_0^\perp(\dd\bm{x}_0)\dd t,
\label{eq:dummy-death-loss}
\end{align}
where the second equality follows from
\(\delta_{\bar{\bm{x}}_1}(X)=1\). Likewise, for the pure-birth part,
\(m_t=t^2\), \(\bm{\eta}_t=\bm{x}_1\),
\(\bm{u}_t=\bm{0}\), and \(g_t=2/t\), we have
\begin{align}
\mathcal L_{\cre}(\bar{\bm{x}}_0)
&=
\int_0^1\int_{X\times X}\int_X
\ell_t^{\cre}(\bm{x})t^2
\mathcal N(\bm{x}\mid\bm{x}_1,\sigma^2\Id)\,\dd\bm{x}\,
(\delta_{\bar{\bm{x}}_0}\otimes\mu_1^\perp)
(\dd\bm{x}_0,\dd\bm{x}_1)\dd t
\notag\\
&=
\int_0^1\int_X\int_X
\ell_t^{\cre}(\bm{x})t^2
\mathcal N(\bm{x}\mid\bm{x}_1,\sigma^2\Id)\,\dd\bm{x}\,
\mu_1^\perp(\dd\bm{x}_1)\dd t.
\label{eq:dummy-birth-loss}
\end{align}
Thus the pure-death contribution is independent of
\(\bar{\bm{x}}_1\), and the pure-birth contribution is independent of
\(\bar{\bm{x}}_0\). Since the remaining CUFM loss contains neither dummy
point, the full objective is unchanged for every parameter pair
\((\bm{\theta},\bm{\phi})\) under any admissible dummy-point choice, and
hence so are its minimizers.
\end{proof}

\section{Proof of Lemma~\ref{lem:exact-dirac-geodesic}}
\label{sec:exact-dirac-geodesic-proof}

\begin{proof}
Let \(\bm{z}=(\bm{x}_0,\bm{x}_1)\),
\(m_i=\dd\Gamma_i^\star/\dd\lambda\).
The explicit branch formulas give jointly Borel maps
\((t,\bm z)\mapsto m_t(\bm z)\) and
\((t,\bm z)\mapsto\bm\eta_t(\bm z)\), together with the pointwise bound \(
m_t(\bm z)\leq(1-t)m_0(\bm z)+t\,m_1(\bm z)
\). Consequently, for every fixed \(t\in[0,1]\),
\(
\int_Zm_t\,\dd\lambda
\leq(1-t)\mu_0(X)+t\mu_1(X)<\infty
\).
Thus the exact Dirac marginal is the well-defined finite Borel measure
\[
\rho_t^0
:=\int_Zm_t(\bm z)\delta_{\bm\eta_t(\bm z)}\lambda(\dd\bm z).
\]
This measure-valued integral means that, for every bounded Borel function
\(\psi\),
\begin{equation}
\int_X\psi(\bm y)\rho_t^0(\dd\bm y)
=\int_Zm_t(\bm z)\psi(\bm\eta_t(\bm z))\lambda(\dd\bm z).
\label{eq:exact-path-testing-proof}
\end{equation}
At the endpoints,
\(
\rho_0^0=(\pi_0)_\#\Gamma_0^\star=\mu_0,\, 
\rho_1^0=(\pi_1)_\#\Gamma_1^\star=\mu_1
\).

We next identify the fields associated with this path. Set
\begin{equation}
\rho_t^{0,\bm{z}}
:=m_t(\bm{z})\delta_{\bm{\eta}_t(\bm{z})},
\qquad
\bm{u}_t^{\bm{z}}:=\bm{\eta}_t'(\bm{z}),
\qquad
g_t^{\bm{z}}:=
\begin{cases}
m_t'(\bm z)/m_t(\bm z),&m_t(\bm z)>0,\\
0,&m_t(\bm z)=0,
\end{cases}
\label{eq:conditional-dirac-triplet}
\end{equation}
The zero convention does not affect any later weighted quantity because
all relevant integrals contain the factor \(m_t\); in particular,
\(m_tg_t^{\bm z}=m_t'\) on \(0<t<1\). The explicit branch formulas provide
jointly Borel versions of \((t,\bm z)\mapsto\bm u_t^{\bm z}\) and
\((t,\bm z)\mapsto g_t^{\bm z}\), as required below for the space--time
measure, Fubini and disintegration, and the posterior averages. Define the positive Borel measure
\begin{equation}\label{eq:MDef}
\mathsf M(\dd t,\dd\bm{z},\dd\bm{x})
:=\,m_t(\bm{z})\delta_{\bm{\eta}_t(\bm{z})}(\dd\bm{x})\lambda(\dd\bm{z})\dd t = \rho_t^{0,\bm{z}}(\dd \bm{x})\lambda(\dd\bm{z})\dd t
\end{equation}
on \((0,1)\times Z\times X\). The mass bound gives
\(
\mathsf M((0,1)\times Z\times X)
=\int_0^1\int_Zm_t\,\dd\lambda\dd t
\leq(\mu_0(X)+\mu_1(X))/2<\infty
\). 
Its \((t,\bm x)\)-marginal is
\[
R^0(\dd t,\dd\bm x):=\dd t\,\rho_t^0(\dd\bm x).
\]
Since
\((0,1)\), \(X=\R^d\), and \(Z=X\times X\) are Polish spaces, as are
their finite Cartesian products, the disintegration theorem yields a
jointly measurable Markov kernel \(\Pi(\dd\bm z\mid t,\bm x)\) such that
\begin{equation}\label{eq:MEquivDef}
\mathsf M(\dd t,\dd\bm z,\dd\bm x)
=\Pi(\dd\bm z\mid t,\bm x)R^0(\dd t,\dd\bm x).
\end{equation}
Write
\(\Pi_t(\dd\bm{z}\mid\bm{x})
:=\Pi(\dd\bm{z}\mid t,\bm{x})\). We have
\begin{align}
&\int_0^1\int_Z m_t(\bm z)
 \left(\|\bm u_t^{\bm z}\|_2^2+\delta^2|g_t^{\bm z}|^2\right)
\lambda(\dd\bm z)\dd t  \notag\\
&\quad= \int_{(0,1)\times Z\times X} 
\left(\|\bm u_t^{\bm z}\|_2^2+\delta^2|g_t^{\bm z}|^2\right)
\mathsf M(\dd t,\dd\bm{z},\dd\bm{x})\notag\\
&\quad=\int_{(0,1)\times X}\int_Z
\left(\|\bm u_t^{\bm z}\|_2^2+\delta^2|g_t^{\bm z}|^2\right)
\Pi(\dd\bm z\mid t,\bm x)R^0(\dd t,\dd\bm x). \label{eq:ug2eq}
\end{align}
On the other hand,  we have 
\[
\begin{aligned}
& \int_{(0,1)\times Z\times X}  
\left(\|\bm u_t^{\bm z}\|_2^2+\delta^2|g_t^{\bm z}|^2\right)
\mathsf M(\dd t,\dd\bm{z},\dd\bm{x})\\
 &\quad =\int_Z\int_0^1\int_X
\left(\|\bm u_t^{\bm z}\|_2^2+\delta^2|g_t^{\bm z}|^2\right)
\rho_t^{0,\bm{z}}(\dd\bm{x})\dd t\lambda(\dd\bm{z})\\
&\quad=2\int_Z c_\delta\Big(\pi_0(\bm{z}), \frac{\dd \Gamma_0^\star}{\dd\lambda} 
(\bm{z}), \pi_1(\bm{z}), \frac{\dd \Gamma_1^\star}{\dd\lambda} 
(\bm{z})\Big) \lambda(\dd \bm{z})\\
&\quad=2\WFR_\delta^2(\mu_0,\mu_1)<\infty
\end{aligned}
\]
by the definition of $c_\delta$, $m_i$ and  static optimality.

Because \(\delta>0\) and the integrand in \eqref{eq:ug2eq} is nonnegative, the preceding
derivations imply that, for \(R^0\)-almost every \((t,\bm x)\),
\[
\int_Z\|\bm u_t^{\bm z}\|_2^2
\Pi_t(\dd\bm z\mid\bm x)<\infty,
\qquad
\int_Z|g_t^{\bm z}|^2
\Pi_t(\dd\bm z\mid\bm x)<\infty.
\]
Moreover, since \(\mathsf M\) has finite mass, Cauchy--Schwarz gives
\[
\begin{aligned}
&\int\|\bm u_t^{\bm z}\|_2\,\dd\mathsf M
\leq
\left(\int_0^1\int_Zm_t\|\bm u_t^{\bm z}\|_2^2
\,\dd\lambda\dd t\right)^{1/2}
\mathsf M((0,1)\times Z\times X)^{1/2}<\infty,\\
&\int|g_t^{\bm z}|\,\dd\mathsf M
\leq
\left(\int_0^1\int_Zm_t|g_t^{\bm z}|^2
\,\dd\lambda\dd t\right)^{1/2}
\mathsf M((0,1)\times Z\times X)^{1/2}<\infty,
\end{aligned}
\]
by \eqref{eq:MDef}. Using the disintegration
\(\mathsf M=\Pi_t(\dd\bm z\mid\bm x)R^0(\dd t,\dd\bm x)\), these estimates
imply that, for \(R^0\)-almost every \((t,\bm x)\),
\[
\int_Z\|\bm u_t^{\bm z}\|_2
\Pi_t(\dd\bm z\mid\bm x)<\infty,
\qquad
\int_Z|g_t^{\bm z}|
\Pi_t(\dd\bm z\mid\bm x)<\infty.
\]
Consequently, the following conditional averages are well-defined:
\begin{equation}
\bm{u}_t^0(\bm{x})
=
\int_Z\bm{u}_t^{\bm{z}}
\Pi_t(\dd\bm{z}\mid\bm{x}),
\qquad
g_t^0(\bm{x})
=
\int_Zg_t^{\bm{z}}
\Pi_t(\dd\bm{z}\mid\bm{x}).
\label{eq:exact-dirac-marginal-fields}
\end{equation}
To verify the continuity equation in the distributional sense, let
\(\zeta\in C_c^1((0,1)\times X)\). The product and chain rules along each
conditional weighted-Dirac path give
\[
\frac{\dd}{\dd t}
\bigl[m_t(\bm z)\zeta(t,\bm\eta_t(\bm z))\bigr]
=m_t(\bm z)\bigl(
\partial_t\zeta+\nabla\zeta\cdot\bm u_t^{\bm z}
+\zeta g_t^{\bm z}\bigr)(t,\bm\eta_t(\bm z)).
\]
Integrating in \((t,\bm z)\), the time boundary term vanishes; Fubini and
the above disintegration then yield
\begin{equation}
\int_0^1\int_X
\bigl(\partial_t\zeta+\nabla\zeta\cdot\bm u_t^0
+\zeta g_t^0\bigr)\rho_t^0(\dd\bm x)\dd t=0.
\label{eq:exact-dirac-marginal-continuity}
\end{equation}
For the one-sided branches, the singular behavior of \(g_t^{\bm z}\) at
\(t=0\) or \(t=1\) causes no difficulty: one has
\(m_tg_t^{\bm z}=m_t'\) on \(0<t<1\), and the test function vanishes near
both temporal endpoints. Therefore
\(\partial_t\rho_t^0+\nabla\cdot(\rho_t^0\bm u_t^0)=\rho_t^0g_t^0\)
in the distributional sense, and the endpoint conditions in
\eqref{eq:dynamic-wfr} hold.

To prove optimality, Jensen's inequality gives, for
\(R^0\)-almost every \((t,\bm{x})\), the two estimates
\begin{equation}
\|\bm{u}_t^0(\bm{x})\|_2^2
\leq
\int_Z\|\bm{u}_t^{\bm{z}}\|_2^2
\Pi_t(\dd\bm{z}\mid\bm{x}),
\qquad
|g_t^0(\bm{x})|^2
\leq
\int_Z|g_t^{\bm{z}}|^2
\Pi_t(\dd\bm{z}\mid\bm{x}).
\label{eq:posterior-jensen}
\end{equation}
Recall the dynamic action
\(
\mathcal A_\delta(\rho,\bm{u},g)
:=
\frac12\int_0^1\int_X
\left(\|\bm{u}_t\|_2^2+\delta^2|g_t|^2\right)
\rho_t(\dd\bm{x})\dd t.
\)
Integrating \eqref{eq:posterior-jensen} gives
\begin{align}
\mathcal A_\delta
(\rho^0,\bm{u}^0,g^0)
&\leq
\int_Z
\mathcal A_\delta
(\rho^{0,\bm{z}},\bm{u}^{\bm{z}},g^{\bm{z}})
\lambda(\dd\bm{z})
\notag\\
&=
\int_Z
c_\delta\!\left(
\bm{x}_0,m_0(\bm{z});
\bm{x}_1,m_1(\bm{z})
\right)\lambda(\dd\bm{z})
\notag\\
&=J_\delta(\Gamma_0^\star,\Gamma_1^\star)
\notag\\
&=
\WFR_\delta^2(\mu_0,\mu_1).
\label{eq:exact-dirac-action-bound}
\end{align}
The four lines follow, respectively, from posterior Jensen, the optimality
of each conditional weighted-Dirac path, the definition of the static
semi-coupling objective, and the optimality of the complete semi-coupling.
Conversely, admissibility gives
\(
\WFR_\delta^2(\mu_0,\mu_1)
\leq
\mathcal A_\delta(\rho^0,\bm{u}^0,g^0)
\).
Hence equality holds throughout \eqref{eq:exact-dirac-action-bound}; the
limiting fields solve the dynamic WFR problem.

It remains to verify the constant-speed assertion. For
\(0\leq s<t\leq1\), coupling the time-\(s\) and time-\(t\) conditional
weighted Diracs through the same \(\bm z\) gives an admissible
semi-coupling between \(\rho_s^0\) and \(\rho_t^0\). We first note that every
conditional branch has constant WFR speed: For the death
branch, \(m_r=m_0(1-r)^2\) at a fixed spatial location, and
\(c_\delta(\bm x,m_s;\bm x,m_t)
=2\delta^2(\sqrt{m_s}-\sqrt{m_t})^2
=2\delta^2m_0\lvert t-s\rvert^2
=\lvert t-s\rvert^2c_\delta(\bm x,m_0;\bm x,0)\);  for the birth branch \(m_r=m_1r^2\), the same calculation gives
\(c_\delta(\bm x,m_s;\bm x,m_t)
=\lvert t-s\rvert^2c_\delta(\bm x,0;\bm x,m_1)\). The above observation implies that 
\[
\begin{aligned}
\WFR_\delta^2(\rho_s^0,\rho_t^0)
&\leq
\int_Zc_\delta\bigl(
\bm\eta_s(\bm z),m_s(\bm z);
\bm\eta_t(\bm z),m_t(\bm z)\bigr)\lambda(\dd\bm z)\\
&=\lvert t-s\rvert^2
\int_Zc_\delta\bigl(
\bm x_0,m_0(\bm z);\bm x_1,m_1(\bm z)\bigr)\lambda(\dd\bm z)\\
&=\lvert t-s\rvert^2\WFR_\delta^2(\mu_0,\mu_1),
\end{aligned}
\]
in which the first equality holds for the singular part in $\lambda$ as shown above, and the regular part as established in \cite{wfrfm}. Thus
\(\WFR_\delta(\rho_s^0,\rho_t^0)
\leq\lvert t-s\rvert\WFR_\delta(\mu_0,\mu_1)\). The triangle-inequality
argument in \cite[Appendix~A.5, Eqs.~(A.30)--(A.32)]{wfrfm} now gives
\[
\begin{aligned}
\WFR_\delta(\mu_0,\mu_1)
&\leq
\WFR_\delta(\mu_0,\rho_s^0)
+\WFR_\delta(\rho_s^0,\rho_t^0)
+\WFR_\delta(\rho_t^0,\mu_1)\\
&\leq
s\,\WFR_\delta(\mu_0,\mu_1)
+(t-s)\WFR_\delta(\mu_0,\mu_1)
+(1-t)\WFR_\delta(\mu_0,\mu_1)\\
&=\WFR_\delta(\mu_0,\mu_1).
\end{aligned}
\]
All inequalities are therefore equalities, and in particular
\(
\WFR_\delta(\rho_s^0,\rho_t^0)
=\lvert t-s\rvert\WFR_\delta(\mu_0,\mu_1)
\). 
Hence \(\rho^0\) is a constant-speed WFR geodesic. 

The equality case also identifies the conditional training fields. For a
probability measure \(\Pi\) and a square-integrable vector \(U\),
\begin{equation}\label{eq:VarDef}
\mathbb E\|U\|_2^2-\|\mathbb EU\|_2^2
=\mathbb E\|U-\mathbb EU\|_2^2.
\end{equation}
Let $\bm{Z}\sim \Pi_t(\cdot\mid\bm x)$. Apply identity \eqref{eq:VarDef} under \(\Pi_t(\dd\bm z\mid\bm x)\) to
\(U=\bm u_t^{\bm Z}\) and to \(U=g_t^{\bm Z}\). Using the equality case of
\eqref{eq:exact-dirac-action-bound}, the posterior variance identity yields
\begin{equation}
\begin{aligned}
0
&=\int_Z\mathcal A_\delta
(\rho^{0,\bm z},\bm u^{\bm z},g^{\bm z})\lambda(\dd\bm z)
-\mathcal A_\delta(\rho^0,\bm u^0,g^0)\\
&=\frac12\int_0^1\int_X\int_Z
\left[
\|\bm u_t^{\bm z}-\bm u_t^0(\bm x)\|_2^2
+\delta^2|g_t^{\bm z}-g_t^0(\bm x)|^2
\right]
\Pi_t(\dd\bm z\mid\bm x)\rho_t^0(\dd\bm x)\dd t.
\end{aligned}
\label{eq:zero-posterior-variance}
\end{equation}
This gives the following loss equivalence. For
square-integrable candidate fields \((\bm{v},g)\), let
\[
\mathcal L_{\mathrm{UFM}}^0(\bm{v},g)
:=
\int_0^1\int_X
\left(
\|\bm{v}_t-\bm{u}_t^0\|_2^2
+\kappa_{\mathrm{FM}}|g_t-g_t^0|^2
\right)\rho_t^0(\dd\bm{x})\dd t.
\]
The conditional expectation  and \eqref{eq:zero-posterior-variance} imply the relation
\begin{align}
\mathcal L_{\mathrm{CUFM}}^0(\bm{v},g)
&=
\mathcal L_{\mathrm{UFM}}^0(\bm{v},g)+
\int_0^1\int_X
\left[
\Var_{\Pi_t(\cdot\mid\bm{x})}(\bm{u}_t^{\bm{Z}})
+\kappa_{\mathrm{FM}}
\Var_{\Pi_t(\cdot\mid\bm{x})}(g_t^{\bm{Z}})
\right]
\rho_t^0(\dd\bm{x})\dd t
\notag\\
&=
\mathcal L_{\mathrm{UFM}}^0(\bm{v},g).
\label{eq:zero-bandwidth-loss-decomposition}
\end{align}
Thus the minimizer of $\mathcal L_{\mathrm{CUFM}}^0$ is
\((\bm{u}^0,g^0)\), up to
\(\rho_t^0(\dd\bm{x})\dd t\)-null sets.
\end{proof}

\section{Proof of Theorem~\ref{thm:complete-wfr-recovery}}
\label{sec:wfr-recovery-proof}

\begin{lemma}
\label{lem:quadratic-perspective-duality}
Let \(S=(0,1)\times\R^d\) and \(k\in\mathbb N\). Let \(R\) be a finite
nonnegative Radon measure on \(S\), and let \(H\) be a finite
\(\R^k\)-valued Radon measure such that \(H\ll R\) and
\(\dd H/\dd R\in L^2(R;\R^k)\). Then the quadratic
functional
\[
\mathcal F_k(R,H)
:=
\int_S\left\|\frac{\dd H}{\dd R}\right\|_2^2\dd R
\]
is weak-* lower semicontinuous on finite-energy pairs.
\end{lemma}

\begin{proof}
Set \(h:=\dd H/\dd R\). For every
\(\bm\phi\in C_0(S;\R^k)\),
\[
2\int_S\bm\phi\cdot\dd H
-\int_S\|\bm\phi\|_2^2\dd R
=
\mathcal F_k(R,H)-\|h-\bm\phi\|_{L^2(R;\R^k)}^2,
\]
so the supremum is at most \(\mathcal F_k(R,H)\). Since \(S\) is a
locally compact Polish space and \(R\) is a finite Radon measure,
\(C_c(S;\R^k)\) is dense in \(L^2(R;\R^k)\). Hence there exists a
sequence \((\bm\phi_n)_n\subset C_c(S;\R^k)\) such that
\(\|\bm\phi_n-h\|_{L^2(R;\R^k)}\to0\). Substituting \(\bm\phi_n\) into
the preceding identity gives
\[
2\int_S\bm\phi_n\cdot\dd H
-\int_S\|\bm\phi_n\|_2^2\dd R
\longrightarrow
\mathcal F_k(R,H).
\]
Since \(C_c(S;\R^k)\subset C_0(S;\R^k)\), the supremum over
\(C_0(S;\R^k)\) is therefore at least \(\mathcal F_k(R,H)\). Combined
with the opposite inequality proved above, this establishes the dual
representation
\[
\mathcal F_k(R,H)
=
\sup_{\bm\phi\in C_0(S;\R^k)}
\left\{
2\int_S\bm\phi\cdot\dd H
-\int_S\|\bm\phi\|_2^2\dd R
\right\}.
\]
Now let \(R_n\overset{\ast}{\rightharpoonup}R\) and \(H_n\overset{\ast}{\rightharpoonup}H\), with
all pairs \((R_n,H_n)\) and \((R,H)\) satisfying the finite-energy
assumptions of the lemma. For each fixed
\(\bm\phi\in C_0(S;\R^k)\), weak-* convergence gives
\[
2\int_S\bm\phi\cdot\dd H
-\int_S\|\bm\phi\|_2^2\dd R
=
\lim_{n\to\infty}
\left(
2\int_S\bm\phi\cdot\dd H_n
-\int_S\|\bm\phi\|_2^2\dd R_n
\right)
\leq
\liminf_{n\to\infty}\mathcal F_k(R_n,H_n).
\]
Taking the supremum over \(\bm\phi\in C_0(S;\R^k)\) and using the dual
representation proves the claimed weak-* lower semicontinuity.
\end{proof}

\begin{proof}[Proof of Theorem~\ref{thm:complete-wfr-recovery}]
Let \(\varphi_\sigma(\bm{x})
:=\mathcal N(\bm{x}\mid\bm{0},\sigma^2\Id)\). The Gaussian marginal is
\begin{equation}
\rho_t^\sigma(\bm{x})
=
\int_Z\rho_t(\bm{x}\mid\bm{z})\lambda(\dd\bm{z})
=
\int_Zm_t(\bm{z})
\varphi_\sigma\bigl(\bm{x}-\bm{\eta}_t(\bm{z})\bigr)
\lambda(\dd\bm{z}).
\label{eq:gaussian-marginal-path-proof}
\end{equation}
By \eqref{eq:exact-path-testing-proof}, this is precisely
\(\rho_t^\sigma=\rho_t^0*\varphi_\sigma\). Fix \(t\in[0,1]\) and \(\psi\in C_b(X)\), and define
\(F_\sigma(\bm z)
:=m_t(\bm z)(\psi*\varphi_\sigma)(\bm\eta_t(\bm z))\).
Then Fubini's theorem gives
\[
\int_X\psi(\bm x)\rho_t^\sigma(\dd\bm x)
=\int_ZF_\sigma(\bm z)\lambda(\dd\bm z).
\]
For every \(\bm z\),
\(F_\sigma(\bm z)\to
F_0(\bm z):=m_t(\bm z)\psi(\bm\eta_t(\bm z))\), and
\(\lvert F_\sigma(\bm z)\rvert
\leq m_t(\bm z)\|\psi\|_\infty\).
The dominating function belongs to \(L^1(\lambda)\) by the fixed-time
mass bound. The dominated convergence theorem and
\eqref{eq:exact-path-testing-proof} therefore yield
\(\int_X\psi\,\rho_t^\sigma(\dd\bm{x})
\to\int_X\psi\,\rho_t^0(\dd\bm{x})\). Hence
\begin{equation}
\rho_t^\sigma\rightharpoonup\rho_t^0
\qquad\text{ as }\sigma\to0.
\label{eq:gaussian-path-limit}
\end{equation}
Consequently, \(\rho_0^\sigma=\mu_0*\varphi_\sigma\rightharpoonup\mu_0\)
and \(\rho_1^\sigma=\mu_1*\varphi_\sigma\rightharpoonup\mu_1\).

Recall that the space--time joint measure constructed in \eqref{eq:MDef} and \eqref{eq:MEquivDef} satisfies  
\[
\mathsf M(\dd t,\dd\bm z,\dd\bm y)
=
\dd t\,m_t(\bm z)\lambda(\dd\bm z)
\delta_{\bm\eta_t(\bm z)}(\dd\bm y)
=
\Pi_t(\dd\bm z\mid\bm y)\rho_t^0(\dd\bm y)\dd t.
\]
By uniqueness of disintegration with respect to \(\dd t\), for
Lebesgue-a.e. \(t\in(0,1)\), the fixed-time joint measure satisfies
\[
m_t(\bm z)\lambda(\dd\bm z)
\delta_{\bm\eta_t(\bm z)}(\dd\bm y)
=
\Pi_t(\dd\bm z\mid\bm y)\rho_t^0(\dd\bm y).
\]
Fix such a \(t\). The definition of the marginal vector field and this
fixed-time identity give
\begin{align}
\rho_t^\sigma(\bm{x})\bm{u}_t^\sigma(\bm{x})
&=
\int_Zm_t(\bm{z})\varphi_\sigma
(\bm{x}-\bm{\eta}_t(\bm{z}))
\bm{u}_t^{\bm{z}}\lambda(\dd\bm{z})
\notag\\
&=
\int_X\varphi_\sigma(\bm{x}-\bm{y})
\bm{u}_t^0(\bm{y})
\rho_t^0(\dd\bm{y}).
\label{eq:gaussian-momentum-convolution}
\end{align}
The same argument applies to the growth field. Since the Gaussian
denominator is positive, we obtain the exact identities
\begin{equation}
\bm{u}_t^\sigma(\bm{x})
=
\frac{(\bm{u}_t^0\rho_t^0)
*\varphi_\sigma(\bm{x})}
{\rho_t^\sigma(\bm{x})},
\qquad
g_t^\sigma(\bm{x})
=
\frac{(g_t^0\rho_t^0)
*\varphi_\sigma(\bm{x})}
{\rho_t^\sigma(\bm{x})}.
\label{eq:gaussian-field-ratios}
\end{equation}

It remains to prove mean-square convergence. Define
\begin{equation}
E_u^\sigma
:=\int_0^1\int_X\|\bm{u}_t^\sigma\|_2^2
\rho_t^\sigma(\dd\bm{x})\dd t,
\qquad
E_g^\sigma
:=\int_0^1\int_X|g_t^\sigma|^2
\rho_t^\sigma(\dd\bm{x})\dd t,
\label{eq:gaussian-field-energies}
\end{equation}
and define \(E_u^0\) and \(E_g^0\) analogously. For fixed
\((t,\bm x)\), apply Jensen's inequality to the probability measure
\(\varphi_\sigma(\bm x-\bm y)\rho_t^0(\dd\bm y)
/\rho_t^\sigma(\bm x)\). The first ratio in
\eqref{eq:gaussian-field-ratios} then gives
\[
\|\bm u_t^\sigma(\bm x)\|_2^2
\leq
\frac{\displaystyle\int_X
\varphi_\sigma(\bm x-\bm y)\|\bm u_t^0(\bm y)\|_2^2
\rho_t^0(\dd\bm y)}{\rho_t^\sigma(\bm x)}.
\]
Multiplying by \(\rho_t^\sigma(\bm x)\), integrating in \(\bm x\), and
using Tonelli's theorem and
\(\int_X\varphi_\sigma(\bm x-\bm y)\dd\bm x=1\), we obtain
\[
\int_X\|\bm u_t^\sigma(\bm x)\|_2^2
\rho_t^\sigma(\dd\bm x)
\leq
\int_X\|\bm u_t^0(\bm y)\|_2^2\rho_t^0(\dd\bm y).
\]
Integration in \(t\), followed by the identical scalar argument for
\(g_t^\sigma\), yields \(E_u^\sigma\leq E_u^0\) and
\(E_g^\sigma\leq E_g^0\). Moreover, exact dynamic optimality gives
\(
\frac12\bigl(E_u^0+\delta^2E_g^0\bigr)
=\WFR_\delta^2(\mu_0,\mu_1)<\infty
\). 
Hence,
\begin{equation}
\limsup_{\sigma\to0}E_u^\sigma\leq E_u^0< \infty,
\qquad
\limsup_{\sigma\to0}E_g^\sigma\leq E_g^0< \infty.
\label{eq:gaussian-energy-limsup}
\end{equation}
For the reverse inequality, let \(S=(0,1)\times\R^d\) and define the
space--time mass, momentum, and growth measures
\[
\begin{aligned}
&R^\sigma:=\rho_t^\sigma(\dd\bm x)\dd t,
\quad W^\sigma:=\bm u^\sigma R^\sigma,
\quad G^\sigma:=g^\sigma R^\sigma,\\
&R^0:=\rho_t^0(\dd\bm x)\dd t,
\quad W^0:=\bm u^0R^0,
\quad G^0:=g^0R^0.
\end{aligned}
\]
The mass calculation above and preservation of mass under Gaussian
convolution give
\(
R^\sigma(S)=R^0(S)
=\int_0^1\int_Zm_t\,\dd\lambda\dd t<\infty
\).
Furthermore, Cauchy--Schwarz gives
\begin{align*}
|W^\sigma|(S)
&=\int_S\|\bm u^\sigma\|_2\,\dd R^\sigma
\leq(E_u^\sigma)^{1/2}(R^\sigma(S))^{1/2}<\infty,\\
|G^\sigma|(S)
&=\int_S|g^\sigma|\,\dd R^\sigma
\leq(E_g^\sigma)^{1/2}(R^\sigma(S))^{1/2}<\infty.
\end{align*}
The same estimates apply to \(W^0\) and \(G^0\). Denote by
\(\mathcal M(S)\) the Banach space of finite signed regular Borel
measures on \(S\), with the total-variation norm, and by
\(\mathcal M(S;\R^d)\) the corresponding space of finite
\(\R^d\)-valued regular Borel measures of finite total variation. Hence
\(R^\sigma,R^0,G^\sigma,G^0\in\mathcal M(S)\) and
\(W^\sigma,W^0\in\mathcal M(S;\R^d)\). The spatial convolution identities
\[
R^\sigma=R^0*_x\varphi_\sigma,
\qquad W^\sigma=W^0*_x\varphi_\sigma,
\qquad G^\sigma=G^0*_x\varphi_\sigma
\]
give \(R^\sigma \overset{\ast}{\rightharpoonup}R^0\) and
\(G^\sigma\overset{\ast}{\rightharpoonup}G^0\) in \(C_0(S)^*\), and
\(W^\sigma\overset{\ast}{\rightharpoonup}W^0\) in \(C_0(S;\R^d)^*\).
Here \(*_x\) denotes convolution only in the
spatial variable; for fixed \(t\), this is the same convolution denoted
simply by \(*\) in \eqref{eq:gaussian-field-ratios}. For
\(k\in\{1,d\}\), write
\(\mathcal F_k(R,H):=
\int_S\|\dd H/\dd R\|_2^2\dd R\)
for the quadratic functional of a finite-energy pair
\((R,H)\). By definition,
\(\mathcal F_d(R^\sigma,W^\sigma)=E_u^\sigma\) and
\(\mathcal F_d(R^0,W^0)=E_u^0\), while
\(\mathcal F_1(R^\sigma,G^\sigma)=E_g^\sigma\) and
\(\mathcal F_1(R^0,G^0)=E_g^0\).
Lemma~\ref{lem:quadratic-perspective-duality} shows that these functionals
are weak-* lower semicontinuous on finite-energy pairs. Therefore,
\[
E_u^0\leq\liminf_{\sigma\to0}E_u^\sigma,
\qquad
E_g^0\leq\liminf_{\sigma\to0}E_g^\sigma.
\]
Combining these inequalities
with \eqref{eq:gaussian-energy-limsup} gives
\(E_u^\sigma\to E_u^0\) and \(E_g^\sigma\to E_g^0\).

Expanding the squares and using \eqref{eq:gaussian-field-ratios} together
with Fubini's theorem gives
\begin{equation}
\begin{aligned}
&\int_0^1\int_{X\times X}
\|\bm{u}_t^\sigma(\bm{x})-\bm{u}_t^0(\bm{y})\|_2^2
\,\mathsf P_t^\sigma(\dd\bm{y},\dd\bm{x})\dd t
=E_u^0-E_u^\sigma,\\
&\int_0^1\int_{X\times X}
|g_t^\sigma(\bm{x})-g_t^0(\bm{y})|^2
\,\mathsf P_t^\sigma(\dd\bm{y},\dd\bm{x})\dd t
=E_g^0-E_g^\sigma.
\end{aligned}
\label{eq:gaussian-coupled-pythagoras}
\end{equation}
Both right-hand sides tend to zero by the energy convergence established
above, proving the asserted convergence.
\end{proof}

\section{Proof of Proposition~\ref{prop:transport-branch-control}}
\label{sec:source-complete-proof}

\begin{proof}
We prove the claim for a fixed \(i\in\{0,1\}\). Since \(\gamma^\star\) has finite OET objective, \(\KL(\eta_i\mid\mu_i)<\infty\), and therefore
\(\eta_i\ll\mu_i\). Recall the Lebesgue decomposition
\[
\mu_i=w_i\eta_i+\mu_i^\perp,
\qquad
\mu_i^\perp\perp\eta_i.
\]
By singularity there exists a measurable
set \(N_i\subset X\) such that \(\eta_i(N_i)=0\) and
\(\mu_i^\perp(X\setminus N_i)=0\). Let
\(A_i:=\{x\in X:w_i(x)=0\}\setminus N_i\). On \(A_i\), both terms in
the Lebesgue decomposition vanish, and hence
\[
\mu_i(A_i)
=\int_{A_i}w_i(x)\,\eta_i(\dd x)+\mu_i^\perp(A_i)
=0.
\]
Since \(\eta_i\ll\mu_i\), it follows that \(\eta_i(A_i)=0\). Together with \(\eta_i(N_i)=0\),
this gives \(\eta_i(\{w_i=0\})=0\), so
\(w_i>0\) \(\eta_i\)-almost everywhere. Next use \(\eta_i=(\pi_i)_\#\gamma^\star\). By the push-forward identity,
\begin{align*}
\gamma^\star\!\left(\{z:w_i(\pi_i(z))=0\}\right)
&=(\pi_i)_\#\gamma^\star\!\left(\{x:w_i(x)=0\}\right)=\eta_i\!\left(\{x:w_i(x)=0\}\right)=0.
\end{align*}
Consequently,
\[
w_i\circ\pi_i>0\quad\gamma^\star\text{-a.e.},
\qquad
\Gamma_i^{\tr}=(w_i\circ\pi_i)\gamma^\star.
\]
The second identity immediately gives
\(\Gamma_i^{\tr}\ll\gamma^\star\). Conversely, if \(A\subset Z\) is
measurable and \(\Gamma_i^{\tr}(A)=0\), then
\(0=\int_A(w_i\circ\pi_i)\,\gamma^\star(\dd z)\).
The integrand is strictly positive \(\gamma^\star\)-almost everywhere, so \(\gamma^\star(A)=0\). Thus \(\gamma^\star\ll\Gamma_i^{\tr}\), and therefore
\(\Gamma_i^{\tr}\sim\gamma^\star\). Applying the argument for
\(i=0\) and \(i=1\) proves the equivalence assertion. It remains to prove
the two domination relations. Recall the three decompositions
\[
q=\Gamma_0^\star+\Gamma_1^{\cre},
\qquad
\Gamma_0^\star=\Gamma_0^{\tr}+\Gamma_0^{\ann},
\qquad
\Gamma_1^\star=\Gamma_1^{\tr}+\Gamma_1^{\cre}.
\]
The first identity directly gives \(\Gamma_0^\star\ll q\). To prove the target
relation, let \(A\subset Z\) be measurable and assume \(q(A)=0\).
Since both summands in \(q\) are nonnegative measures,
\(\Gamma_0^\star(A)=0\) and \(\Gamma_1^{\cre}(A)=0\). Moreover,
the second identity and nonnegativity give \(\Gamma_0^{\tr}(A)=0\).
The equivalence just proved gives
\(\Gamma_1^{\tr}\ll\Gamma_0^{\tr}\), and hence
\(\Gamma_1^{\tr}(A)=0\). Finally, the third identity gives
\[
\Gamma_1^\star(A)
=\Gamma_1^{\tr}(A)+\Gamma_1^{\cre}(A)
=0.
\]
Therefore \(\Gamma_1^\star\ll q\).
\end{proof}

\section{Experimental settings}
\label{sec:experimental-settings}

\textbf{Data and OET.}
The data in Section~\ref{subsec:toy-experiment} are generated with NumPy
seed 20260914 using the counts, centers, and covariance in
Table~\ref{tab:toy-distributions}. All endpoint samples have unit mass.
The logarithmic OET problem is solved in float64 using
\texttt{mm\_unbalanced} from POT 0.9.7 on the full \(2000\times3200\)
cost matrix. The numerical parameters are listed in
Table~\ref{tab:experimental-settings}.

\textbf{Networks and training.}
The velocity and growth networks are separate multilayer perceptrons.
Both take the three state coordinates and time as inputs, with linear
outputs of dimension three and one, respectively. Hidden layers use
LeakyReLU with negative slope 0.01. We use Adam with
\(\beta=(0.9,0.999)\), \(\epsilon=10^{-8}\), and zero weight decay;
the learning rate follows a cosine schedule. Training uses float32, with
seed 20260924 for Figure~\ref{fig:simulated-data-experiment} and
Table~\ref{tab:toy-mass-errors}, and seeds 20260924, 20260925, and 20260926
for the multi-$\delta$ comparison.

\begin{table}[H]
\centering
\small
\setlength{\tabcolsep}{14pt}
\renewcommand{\arraystretch}{1.05}
\begin{tabular}{@{}lcc@{}}
\toprule
Parameter & Symbol & Value\\
\midrule
WFR scale & $\delta$ & $1$\\
Velocity network hidden layers & $L_v$ & $4$\\
Growth network hidden layers & $L_g$ & $3$\\
Hidden layer width & $n_{\mathrm{hidden}}$ & $128$\\
Batch size & $b$ & $1024$\\
Training updates & $N_{\mathrm{train}}$ & $1000$\\
Initial learning rate & $\eta_0$ & $10^{-3}$\\
Minimum learning rate & $\eta_{\min}$ & $10^{-5}$\\
Conditional noise scale & $\sigma$ & $0.05$\\
Growth loss weight & $\kappa_{\mathrm{FM}}$ & $1$\\
OET plan regularization & $\varepsilon_{\mathrm{reg}}$ & $0$\\
Maximum OET iterations & $N_{\mathrm{OET}}$ & $1000$\\
OET stopping tolerance & $\tau_{\mathrm{OET}}$ & $10^{-15}$\\
\bottomrule
\end{tabular}
\caption{Numerical parameters for the simulated-data experiment.}
\label{tab:experimental-settings}
\end{table}

\textbf{Software and computational resources.}
The implementation uses Python 3.10, PyTorch 2.1.2, NumPy 1.24.4,
SciPy 1.15.3, and POT 0.9.7. GPU computations run on an NVIDIA RTX 4090
with CUDA 12.1.
We also thank the High-performance Computing Platform of Peking University
for providing the computational resources for this research.

\bibliographystyle{abbrv}
\bibliography{references}

\end{document}